\documentclass[11pt,reqno]{amsart}

\usepackage[normalem]{ulem}

\usepackage[utf8]{inputenc}
\usepackage[T1]{fontenc}
\usepackage{mlmodern}       
\usepackage{bbm}            
 \usepackage{tikz-cd}
\DeclareFontFamily{U}{wncy}{}
\DeclareFontShape{U}{wncy}{m}{n}{<->wncyr10}{}
\DeclareSymbolFont{mcy}{U}{wncy}{m}{n}
\DeclareMathSymbol{\Sh}{\mathord}{mcy}{"58}

\usepackage{amsmath}
\usepackage{mathtools}     
\usepackage{amsfonts}
\usepackage{amssymb}
\usepackage{amsthm}
\usepackage{thm-restate}

\makeatletter
\@ifundefined{newcounteralias}{}{%
  \renewcommand{\thmt@autorefsetup}{%
    \@xa\def\csname\thmt@envname autorefname\@xa\endcsname
      \@xa{\thmt@thmname}%
  }%
}
\makeatother
\usepackage{mathrsfs}
\usepackage[margin=1in]{geometry}

\numberwithin{equation}{section}

\DeclareFontFamily{U}{mathx}{} 
\DeclareFontShape{U}{mathx}{m}{n}{<-> mathx10}{}
\DeclareSymbolFont{mathx}{U}{mathx}{m}{n}
\DeclareMathAccent{\widehat}{0}{mathx}{"70}
\DeclareMathAccent{\widecheck}{0}{mathx}{"71}

\usepackage{setspace}
\usepackage{enumitem}
\usepackage{float}
\usepackage{makecell}
\usepackage{tablefootnote}
\usepackage{caption}
\usepackage[labelformat=simple]{subcaption}
\usepackage{csquotes}      
\newlist{enumlemma}{enumerate}{3}
\setlist[enumlemma]{label*={ (\alph*)}, ref={(\alph*)}}
\newlist{enumcount}{enumerate}{3}
\setlist[enumcount]{label*={ (\arabic*)}, ref={(\arabic*)}}

\usepackage{marginnote}
\usepackage[colorinlistoftodos]{todonotes}

\usepackage[most]{tcolorbox}
\tcbuselibrary{theorems, skins, breakable}

\tcbset{
    sharp/.style={
        sharp corners,
        breakable
    }
}

\newtcolorbox{sumbox}[1][]{
    colback=blue!5!white,
    colframe=blue!75!black,
    fonttitle=\bfseries,
    title={Summary: #1},
    breakable,
    sharp corners
}
\newtcolorbox{chkbox}[1][]{
    colback=yellow!10!white,
    colframe=yellow!50!black,
    fonttitle=\bfseries,
    title={Check: #1},
    breakable,
    sharp corners
}

\usepackage{xcolor}
\usepackage[hypertexnames=false,colorlinks=true,allcolors=blue]{hyperref}

\usepackage[alphabetic, backrefs, abbrev,nobysame,lite]{amsrefs}

\usepackage[capitalize, sort]{cleveref}

\crefformat{section}{\S#2#1#3}

\usepackage[toc, title]{appendix}
\theoremstyle{plain}
\newtheorem{theorem}{Theorem}[section]

\newtheorem*{CORO*}{Corollary}

\newtheorem{proposition}[theorem]{Proposition}
\newtheorem{lemma}[theorem]{Lemma}

\newtheorem{conjecture}[theorem]{Conjecture}
\newtheorem{claim}[theorem]{Claim}
\crefname{claim}{Claim}{Claims}

\theoremstyle{definition}
\newtheorem{definition}[theorem]{Definition}
\newtheorem{remark}[theorem]{Remark}

\crefname{setting}{Setting}{Settings}

\crefname{assumption}{Assumption}{Assumptions}

\theoremstyle{remark}
\newtheorem*{remark*}{Remark}
\newtcbtheorem[use counter*=theorem, number within=section, crefname={exercise}{Exercises}]{kextcb}{Key exercise}{
    breakable,
    sharp corners,
    colback=red!1,
    colframe=red!35!black,
    fonttitle=\bfseries
}{ex}

\newtcbtheorem[use counter*=theorem, number within=section, crefname={exercise}{Exercises}]{extcb}{Exercise}{
    breakable,
    sharp corners,
    colback=yellow!1,
    colframe=yellow!35!red,
    fonttitle=\bfseries
}{ex}

\newtcbtheorem[use counter*=theorem, number within=section, crefname={example}{examples}]{egtcb}{Example}{
    breakable,
    sharp,
    colback=yellow!1,
    colframe=yellow!35!black,
    fonttitle=\bfseries
}{eg}

\newtcbtheorem[use counter*=theorem, number within=section, crefname={proposition}{propositions}]{proptcb}{Proposition}{
    breakable,
    sharp,
    colback=green!1,
    colframe=blue!20!black,
    fonttitle=\bfseries
}{prop}

\newtcbtheorem[use counter*=theorem, number within=section, crefname={proposition}{propositions}]{kproptcb}{Proposition}{
    breakable,
    sharp,
    colback=red!1,
    colframe=red!35!black,
    fonttitle=\bfseries
}{prop}

\newtcbtheorem[use counter*=theorem, number within=section, crefname={lemma}{lemmas}]{lemtcb}{Lemma}{
    breakable,
    sharp,
    colback=green!1,
    colframe=green!20!black,
    fonttitle=\bfseries
}{lem}

\newtcbtheorem[use counter*=theorem, number within=section, crefname={notations}{Notations}]{notatcb}{Notations}{
    breakable,
    sharp,
    colback=yellow!1,
    colframe=yellow!35!black,
    fonttitle=\bfseries
}{nota}

\newtcbtheorem[use counter*=theorem, number within=section, crefname={Theorem}{Theorems}]{theoremtcb}{Theorem}{
    breakable,
    sharp,
    colback=red!5,
    colframe=red!35!black,
    fonttitle=\bfseries
}{thm}

\newtcbtheorem[use counter*=theorem, number within=section, crefname={Corollary}{Corollaries}]{corotcb}{Corollary}{
    breakable,
    sharp,
    colback=red!5,
    colframe=red!35!black,
    fonttitle=\bfseries
}{coro}

\newtcbtheorem[use counter*=theorem, number within=section, crefname={Definition}{Definitions}]{defnlemtcb}{Definition/Lemma}{
    breakable,
    sharp,
    colback=red!5,
    colframe=red!35!black,
    fonttitle=\bfseries
}{defn}

\newtcbtheorem[use counter*=theorem, number within=section, crefname={definition}{Definitions}]{defntcb}{Definition}{
    breakable,
    sharp,
    colback=yellow!1,
    colframe=yellow!10!blue,
    fonttitle=\bfseries
}{defn}

\newtcbtheorem[use counter*=theorem, number within=section, crefname={exercise}{Exercises}]{keyrmktcb}{Key Remark}{
    breakable,
    sharp corners,
    colback=red!1,
    colframe=red!35!black,
    fonttitle=\bfseries
}{rmk}

\long\def\symbolfootnote[#1]#2{\begingroup\def\thefootnote{\fnsymbol{footnote}}\footnote[#1]{#2}\endgroup}

\DeclareMathOperator{\rank}{rank}
\DeclareMathOperator{\vol}{vol}

\DeclareMathOperator{\Aut}{Aut}

\DeclareMathOperator{\supp}{supp}

\DeclareMathOperator{\id}{Id}

\providecommand{\restrict}{}
\renewcommand{\restrict}[1]{\raisebox{-.0ex}{$\upharpoonright$}_{#1}}

\renewcommand{\phi}{\varphi}

\renewcommand{\bar}{\overline}

\newcommand{\diff}{\mathrm{Diff}}
\newcommand{\Diff}{\diff}
\newcommand{\Homeo}{\mathrm{Homeo}}

\newcommand{\Sl}{\mathrm{SL}}
\def\SL{\Sl}
\newcommand{\Gl}{\mathrm{GL}}
\def\GL{\Gl}

\newcommand{\SU}{\mathrm{SU}}

\newcommand{\Sp}{\mathrm{Sp}}

\providecommand{\C}{}\renewcommand{\C}{\mathbb{C}}

\providecommand{\F}{}\renewcommand{\F}{\mathbb{F}}

\providecommand{\N}{}\renewcommand{\N}{\mathbb{N}}

\providecommand{\Q}{}\renewcommand{\Q}{\mathbb{Q}}
\providecommand{\R}{}\renewcommand{\R}{\mathbb{R}}

\providecommand{\Z}{}\renewcommand{\Z}{\mathbb{Z}}

\providecommand{\Nbb}{}\renewcommand{\Nbb}{\mathbb{N}}
\providecommand{\Rbb}{}\renewcommand{\Rbb}{\mathbb{R}}

\def\calA{\mathcal A}

\newcommand{\Ocal}{\mathcal{O}}
\newcommand{\Fcal}{\mathcal{F}}
\newcommand{\Hcal}{\mathcal{H}}

\newcommand{\Ucal}{\mathcal{U}}

\newcommand{\Ecal}{\mathcal{E}}
\newcommand{\Acal}{\mathcal{A}}
\newcommand{\Ccal}{\mathcal{C}}

\newcommand{\Lcal}{\mathcal{L}}
\newcommand{\Gcal}{\mathcal{G}}

\newcommand{\Hsc}{\mathscr{H}}

\newcommand{\Xsc}{\mathscr{X}}

\newcommand{\wtd}{\widetilde}
\newcommand{\what}{\widehat}

\newcommand{\Fr}{\mathrm{Fr}}

\title{Groups with Property (T) and the Zimmer program}

\author[H.~Lee]{Homin Lee}
\address{HCMC, Korea Institute for Advanced Study, Seoul, South Korea}
\email{hominlee@kias.re.kr}

\author[N.~Miller]{Nicholas Miller}
\address{Department of Mathematics and Statistics, Villanova University, Villanova, PA, 19085}
\email{nicholas.miller@villanova.edu}
\date{}

\begin{document}


\begin{abstract}
Suppose that $\Gamma$ is a second countable Hausdorff group with Property (T) which acts continuously by $C^r$-diffeomorphisms on a closed connected $d$-manifold, preserving a Borel probability measure.
Then we show that there is a threshold $r_0(d)$ such that whenever $r\ge r_0(d)$, the existence of a measurable invariant Riemannian metric forces the action to factor through a compact group.
More precisely, we show that the action preserves a $C^{r-1-\delta}$-Riemannian metric for every $0<\delta<1$ when $r$ is finite, and a smooth Riemannian metric when $r=\infty$.
Our approach is based on the construction of almost invariant probability measures on the space of local metric configurations.
Combining Property (T) with a local-to-global argument, we obtain a continuous $\Gamma$-invariant Riemannian metric on the entire manifold, which we then smooth to the claimed regularity.

This has several applications within the Zimmer program.
In particular, this shows that for $r\ge 9$ every measure-preserving $C^r$-action of a discrete Property (T) group on a closed surface has finite image, which proves Zimmer's surface conjecture.
We also obtain compact factorization for smooth measure-preserving actions on closed connected $d$-manifolds by a) lattices in connected semisimple real Lie groups whose simple factors have real rank at least two, b) lattices in $\Sp(k,1)$ or $\mathrm{F}_4^{-20}$, and c) lattices in semisimple $p$-adic groups whose simple factors all have $p$-adic rank at least two.
In cases (a) and (b) above, we assume that $d$ is smaller than the least dimension of a nontrivial real representation of the ambient Lie algebra. 
For higher-rank lattices, our bounds for compact factorization and finite image are precisely those predicted by Zimmer's conjecture for volume-preserving actions, therefore we resolve Zimmer's conjecture completely in this setting.
In the p-adic case, the compact factorization holds in all dimensions, which also resolves a third conjecture of Zimmer. 
\end{abstract}

\maketitle






\section{Introduction}
Margulis's superrigidity \cite{Margulis1991} classifies the extent to which representations of higher-rank lattices are governed by the representation theory of the ambient Lie group.
In particular, up to finite index and compact error, every finite-dimensional real representation of such a lattice extends continuously to this Lie group.

The Zimmer program \cite{Zimmer1984Volume,ZimmerICM} grew out of an attempt to understand how far this rigidity phenomenon persists when we consider representations of higher-rank groups $G$ and their lattices $\Gamma$ into diffeomorphism groups of closed connected manifolds.
Zimmer's starting point was to pass to the derivative cocycle, which allowed him to study volume-preserving actions in a linear setting using his cocycle superrigidity theorem.
The program has since developed in several directions.

One such line of inquiry begins with a consequence of Margulis's superrigidity theorem; every real representation of a higher-rank lattice has relatively compact image if its dimension is smaller than that of any nontrivial real representation of the ambient Lie group.
Zimmer predicted that representation theory of the ambient Lie group should likewise constrain the dimensions in which lattices can act smoothly by diffeomorphisms on closed connected manifolds with infinite image.
To state this conjecture properly, let $G$ be a connected semisimple real Lie group and define $n_G$ be the lowest dimension of a nontrivial real representation of the Lie algebra $\mathfrak{g}$ and $v_G$ as the minimal codimension of a proper subgroup of $G$.


\begin{conjecture}[Zimmer]\label{conj:zimmerhigherdim}
Suppose that $G$ is a connected semisimple real Lie group $G$ for which all factors have real rank at least $2$ and $\Gamma<G$ is a lattice. If $M$ is a closed connected manifold then
\begin{enumerate}
\item If $\dim(M)<n_G$, then the image of any $\alpha:\Gamma\to\Diff^1_{\vol}(M)$ preserves a Riemannian metric. 
\item If $\dim(M)<v_G$, then the image of any $\alpha:\Gamma\to\Diff^1(M)$ preserves a Riemannian metric. 
\end{enumerate}
If $d_G$ denotes the minimal dimension of a nontrivial homogeneous space $K/C$, where $K$ varies over all compact real forms of simple factors of $G$, then moreover
\begin{enumerate}
\item[(3)] In each of the settings (1), (2), if $\dim(M)<d_G$ then the image of $\alpha$ is finite in their respective cases.
\end{enumerate}
\end{conjecture}


Note that (3) follows from (1), (2) (respectively) by applying Margulis's superrigidity. 
For the exact numerology regarding $n_G$, $v_G$, and $d_G$, see \cite[App A]{BrownFisherHurtado2026}.

Over the last several decades, many authors have obtained partial results in this direction which culminated in a series of major recent advances by Brown, Fisher, and Hurtado \cite{BrownFisherHurtado2020,BrownFisherHurtado2022,BrownFisherHurtado2026} establishing the conjectured dimension bounds for a broad class of higher-rank lattices.
We discuss this in more detail below.

In a similar vein, it has long been expected that higher-rank $p$-adic lattices should not act non-isometrically on closed Riemannian manifolds.
As such, Zimmer also conjectured the following \cite[pg 7]{Zimmer1984Volume}.


\begin{conjecture}[Zimmer]\label{conj:zimmerpadic}
Let $k$ be a non-archimedean local field of characteristic $0$ and $\mathbf{G}$ be an almost $k$-simple group of $k$-rank at least $2$.
Then any smooth, measure-preserving action of a lattice $\Gamma<\mathbf{G}(k)$ on a closed connected manifold $M$ factors through a compact group.
\end{conjecture}


In a different direction, in low dimensions one can ask how much of the rigidity of these lattices already follows simply from having Kazhdan's Property (T).
For example, for actions on the circle Navas \cite{Navas2002} proves that any discrete Property (T) group acting on $S^1$ by $C^{3/2+\epsilon}$-diffeomorphisms has finite image.
In dimension $2$, it is clear that there is faithful action of $\SL_3(\Z)$ on $\mathbb{RP}^2$, however this action does not preserve a probability measure.
This was one of several reasons that led Zimmer to conjecture the following for volume-preserving actions on closed surfaces.


\begin{conjecture}[Zimmer]\label{conj:zimmersurface}
Let $\Gamma$ be a discrete group with Kazhdan's Property (T), then any smooth, volume-preserving action on a closed surface is finite.
\end{conjecture}


Motivated by Conjectures~\ref{conj:zimmerhigherdim}--\ref{conj:zimmersurface} and the preceding discussion, we prove the following theorem, which we then apply in each of the aforementioned settings.


\begin{restatable}{theorem}{maintool}\label{thm:maintool}
Let $d\ge 2$ be a natural number, $\Gamma$ be a second countable Hausdorff group with Kazhdan's Property (T), $M$ a smooth closed connected $d$-manifold, $\mu$ a Borel probability measure on $M$, and $\alpha:\Gamma\to \Diff^{r}_{\mu}(M)$ a continuous homomorphism, where $r$ is an integer with $r\ge r_0(d)=10\lfloor d/4\rfloor+9$. 
If there is a measurable $\Gamma$-invariant Riemannian metric, then for all $0<\delta<1$ there is a $C^{r-1-\delta}$ $\Gamma$-invariant Riemannian metric on $M$.
Moreover, if $r=\infty$, this metric is $C^\infty$ as well.
\end{restatable}


The regularity bound $r_0(d)$ is needed only for \cref{thm:Kha} below.
When $d=2$ so that $M=\Sigma$ is a closed surface, it is well known that the combination of work of Zimmer \cite{Zimmer1984Kazhdan} and the Haagerup property of $\GL_2(\R)$ implies that any probability measure-preserving action on $\Sigma$ admits a measurable invariant metric.
As a consequence, we solve Conjecture \ref{conj:zimmersurface} in greater generality. 


\begin{theorem}\label{thm:mainsurface}
Let $\Gamma$ be a discrete group with Kazhdan's Property (T). Let $\Sigma$ be a closed smooth surface and let $\alpha:\Gamma\to \Diff^{\infty}_{\vol}(\Sigma)$ be a smooth, volume-preserving action on $\Sigma$. Then $\alpha(\Gamma)$ is finite. 
\end{theorem}


For convenience, this is stated identically to Zimmer's conjecture, however, as in Theorem \ref{thm:maintool}, the proof will show the existence of a $C^{8-\delta}$ invariant metric for any $\delta\in(0,1)$ for measure-preserving $C^9$-actions of any Property (T) group for which $\alpha$ is continuous. 

Similarly, the confluence of Theorem \ref{thm:maintool} and cocycle superrigidity for higher-rank lattices yields the following, which provides a complete resolution of Conjecture \ref{conj:zimmerhigherdim}(1) in the smooth setting. 


\begin{theorem}\label{thm:mainhigherdim}
Let $\Gamma$ be a lattice in a connected semisimple Lie group $G$ all of whose simple factors have rank at least $2$ and let $M$ be a closed connected $d$-dimensional manifold.
If $d<n_G$, then the image of any $\alpha:\Gamma\to\Diff^\infty_{\vol}(M)$ preserves a smooth Riemannian metric. 
In particular, if $d<\min\{d_G,n_G\}$ then the image is finite.
\end{theorem}


We remark here that Conjecture \ref{conj:zimmerhigherdim}(2) was obtained by Brown, Fisher, and Hurtado \cite{BrownFisherHurtado2026}.
In contrast to their work, we do not study measures on suspension spaces nor use Strong Property (T) as part of our approach.

Our results in \cref{thm:maintool} also have applications to rank $1$ lattices with Property (T).
In particular, one has cocycle superrigidity statements for such lattices, so we are able to obtain the similar statement for these lattices as a consequence of our work.


\begin{theorem}\label{thm:mainrank1} 
Let $G$ be either $\Sp(k,1)$ for $k\ge 2$ or $\mathrm{F}_4^{-20}$.
Let $\Gamma$ be a lattice in $G$ and let $M$ be a closed connected $d$-dimensional manifold.
If $d$ is less than $4(k+1)$ when $G=\Sp(k,1)$ or $26$ when $G=\mathrm{F}_4^{-20}$, then the image of any $\alpha:\Gamma\to\Diff^\infty_{\vol}(M)$ preserves a smooth Riemannian metric. 
Moreover, if $d$ is less than $4k$ when $G=\Sp(k,1)$ or $16$ when $G=\mathrm{F}_4^{-20}$, then the image of $\alpha$ is finite.
\end{theorem}


Finally, for p-adic lattices, cocycle superrigidity again gives Conjecture \ref{conj:zimmerpadic} in full generality. 


\begin{theorem}\label{thm:mainpadic} 
Let $k$ be a non-archimedean local field of characteristic $0$ and $\mathbf{G}$ be a $k$-semisimple group such that each factor has $k$-rank at least $2$.
Let $\Gamma$ be a lattice in $G=\mathbf{G}(k)$ and let $M$ be a closed connected $d$-dimensional manifold.
Then the image of any $\alpha:\Gamma\to\Diff^\infty_{\vol}(M)$ preserves a smooth Riemannian metric. 
Moreover, if $d<d_G$ where $G$ is a connected semisimple real Lie group with the same absolute type as $\mathbf{G}$, then the image of $\alpha$ is finite.
\end{theorem}

For irreducible lattices, the special case where $d$ is at most the maximal $k$-rank of the factors of $\mathbf{G}$ was recently shown by Gonen Cohen \cite{GonenCohen}, where the action is only assumed to be $C^1$.
Note that even in the p-adic setting, there are actions at or above the threshold $d_G$. 
For example, take $\mathbf{G}=\SU_h$, where $h$ is a positive definite Hermitian form over the imaginary quadratic $\Q(\sqrt{-d})/\Q$.
Then, after choosing an integer structure on $\mathbf{G}$, the lattice $\Gamma=\mathbf{G}(\Z\left[1/p\right])$ embeds densely into $\SU(n)$ and therefore acts smoothly on $\mathbb{CP}^{n-1}$.
Here, $\dim(\mathbb{CP}^{n-1})=2(n-1)$ is the minimal such dimension of an infinite action.
See \cite[Ex 3.1]{GonenCohen} for a more concrete description of this example.

We conclude by mentioning that there are several interesting other classes of Property (T) groups to which \cref{thm:maintool} also applies such as $\Homeo^+(S^1)$, $\Aut(F_n)$ for $n\ge 4$, the loop group of $\SL_n(\C)$ for $n\ge 3$, among others. 
In some cases, such as $\Aut(F_n)$ and $\Homeo(M)$, the automatic continuity property holds as well, so the assumption on $\alpha$ provides no extra restriction.

However continuity of $\alpha$ cannot be relaxed in Theorem \ref{thm:maintool} for certain classes of groups.
To highlight the subtlety, we note that there are smooth, volume-preserving actions of $\Z_p$ on any closed connected smooth Riemannian manifold of dimension $d\ge 2$.
Indeed, using the axiom of choice to find a $\Q$-basis of $\Q_p$, choose a $\Q$-linear injection of $\Q_p$ into $\R$.
Composing the inclusion of $\Z_p$ under this map with $t\mapsto \varphi_t$, where $\varphi_t$ is a faithful volume-preserving flow gives one such $\alpha:\Z_p\to\Diff_{\vol}^\infty(M)$.
Note that $\Z_p$ is compact hence has Property (T).
Moreover, any such homomorphism $\alpha$ cannot even be measurable since $\Z_p$ is Polish and therefore has the property that any measurable homomorphism is automatically a continuous homomorphism. 


\subsection{History of results}


Over the last several decades, there have been many works trying to understand actions of higher-rank lattices and more general Property (T) groups on $d$-manifolds, which have been approached from many different perspectives. 
In the interest of historical deference, we do our best to succinctly survey the long history of these approaches.
As there are many fascinating rigidity results about higher-rank or Property (T) actions on manifolds, we restrict ourselves to only surveying finiteness or isometricity results and related work.
Naturally this account will be incomplete and we apologize for any omissions. 


\subsubsection{Group actions on surfaces}


The program for studying Property (T) actions on surfaces begins with Zimmer himself in \cite{Zimmer1991Spectrum}, where he proves that a smooth, volume-preserving $\Gamma$-action has discrete spectrum and moreover that any $C^1$-action with a periodic point is finite (see also \cite[Thm 4.6]{Fisher}).
The $C^1$ assumption here is used to apply Thurston stability.

For images of lattices in mapping class groups of hyperbolic surfaces, Farb and Masur \cite{FarbMasur}, building on work of Kaimanovich and Masur \cite{KaiMasur}, showed that the image of higher-rank lattices is finite, which reduces the problem to studying the image in $\Diff_0(\Sigma)$ for such groups.
Yeung \cite{Yeung1,Yeung2} also claimed the corresponding theorem for the remaining Property (T) lattices, namely those in $\Sp(n,1)$ and $\mathrm{F}_4^{-20}$.

For the full diffeomorphism group, Farb and Shalen \cite{FarbShalen} showed that real-analytic actions by $\SL_n(\Z)$ on closed hyperbolic surfaces for $n\geq 4$ have finite image.
Rebelo \cite{Rebelo} showed the similar statement for the $2$-torus.
Moreover, Ghys showed this theorem for actions on $S^2$ when $n\ge 5$, which D\'eserti \cite{Deserti} later improved to $n\ge 4$.
No measure-preserving assumption is made in any of these results but real-analyticity is essential in the proofs.
Under the assumption of volume preservation, Polterovich \cite{Polterovich2002} used symplectic geometry and dynamics to show more generally that non-uniform higher-rank lattices cannot act by smooth, volume-preserving diffeomorphisms on any closed surface except $S^2$.
Franks and Handel \cite{FranksHandel2003,FranksHandel2006} give a different proof using techniques in topological dynamics, which reproves this theorem and also gives the result for $S^2$.
More generally, their methods also extend to any finitely generated, almost simple discrete group with a probability measure-preserving $C^1$-action provided the group either a) contains the integer Heisenberg group or b) contains a distortion element and either $\Sigma=S^2$ and the distortion element has at least $3$ periodic points or $\Sigma\neq S^2$ and either $\Gamma$ has Property (T) or the support of the aforementioned measure is infinite.

Notably, none of the aforementioned results apply to uniform lattices with Property (T), even in higher-rank.
Statements removing the non-uniform assumption were given more recently as part of the aforementioned Zimmer program.
Specifically, Brown, Damjanovi\'{c}, and Zhang \cite{BrownDamjanovicZhang2022} and Brown, Fisher, and Hurtado \cite{BrownFisherHurtado2026} show that volume-preserving, $C^1$-actions on closed surfaces are finite. 
Moreover, Brown, Rodriguez Hertz, and Wang \cite[Thm 1.1]{BRHWBoundary} show that if a lattice in $\SL_3(\R)$ admits an infinite-image $C^r$-action on a closed surface for $r>1$, then $\Sigma$ is homeomorphic to $S^2$ or $\mathbb{RP}^2$ and the action is $C^r$-conjugate to a projective action.
There is no assumption of measure preservation in these statements.


\subsubsection{Group actions on higher-dimensional manifolds}

For higher-rank lattices acting on closed connected $d$-dimensional manifolds, the first general results go back to Zimmer's cocycle superrigidity \cite[Thm 3.3]{Zimmer1984Volume}, which implies that every smooth, volume-preserving action preserves a measurable Riemannian metric provided $d<n_G$.
The same theorem of Zimmer used in the surface case gives discrete spectrum \cite{Zimmer1991Spectrum}.
If the action also preserves an affine connection, Zimmer showed that it preserves a smooth Riemannian metric.
In particular, such an action has finite image if $\Gamma$ is a lattice in $\SL_n(\R)$ with $n\geq 3$ and $d<n$ \cite{Zimmer86}.
Fisher and Margulis \cite[Thm 1.1]{FisherMargulis2005} subsequently showed that every isometric action of a discrete group with Property (T) on a closed connected Riemannian manifold is smoothly locally rigid, in the sense that every sufficiently $C^\infty$-close smooth action is smoothly conjugate to the original one.

Subsequently, several finiteness results were obtained by imposing additional geometric hypotheses.
For example, Farb and Shalen \cite[Thm 2]{FarbShalen2002} proved finiteness of certain real-analytic, volume-preserving actions on $4$-manifolds, Cantat \cite{Cantat} and Cantat--Zeghib \cite{CantatZeghib} have finiteness statements in the K\"ahler setting, and Parwani \cite{Parwani} and Zimmermann \cite{Zimmermann} proved finiteness statements for $\F_2$-homology spheres.

Recently, Brown, Fisher, and Hurtado \cite{BrownFisherHurtado2020,BrownFisherHurtado2022,BrownFisherHurtado2026}
made substantial progress by showing every $C^{1+\epsilon}$-action of a higher-rank lattice on a closed connected $d$-dimensional manifold has finite image when $d<r_G$.
Here, $r_G$ denotes the minimal resonant codimension of the ambient group $G$, which we do not define.
They also established the same conclusion when $d=r_G$, provided that the action preserves a volume form.
In particular, their work resolves Conjecture \ref{conj:zimmerhigherdim} for lattices in the $\R$-split groups $\SL_n(\R)$ and $\Sp_{2n}(\R)$.

Their proofs connect several key ideas from different areas in the literature, some of which include the measure-rigidity results of Brown, Rodriguez Hertz, and Wang \cite{BRHW2022}, Lafforgue's Strong Property $(T)$ \cite{Lafforgue,deLaSalle}, and establishing uniform subexponential growth of derivatives in \cite{HKRH}.
In particular, \cite[Thm 1.6]{BRHW2022} shows that such an action preserves a Borel probability measure whenever $d<r_G$, which is an important input to the work of Brown, Fisher, and Hurtado \cite[Thm C]{BrownFisherHurtado2026}.

It is worth mentioning here that Brown, Damjanovi\'c, and Zhang \cite{BrownDamjanovicZhang2022} as well as Brown, Fisher, and Hurtado \cite{BrownFisherHurtado2026} are able to obtain similar results in the $C^1$-setting with $r_G$ replaced by the real rank for simple $G$.
An, Brown, and Zhang \cite{ABZ} also were able to obtain better dimension bounds for many non-split families.

For lattices in $\Sp(k,1)$ and $\mathrm{F}_4^{-20}$ much less has been done.
Corlette and Zimmer \cite{CorletteZimmer} proved a cocycle superrigidity theorem for these lattices and subsequently Fisher and Hitchman gave an $L^2$-cocycle superrigidity theorem.
Applied to the derivative cocycle, this gives a measurable invariant metric for such actions as well as discrete spectrum for smooth, volume-preserving actions of these lattices. 
Fisher also showed that a finite orbit was sufficient for finiteness of the action \cite{Fisher}.

Finally, for $p$-adic lattices there has been some recent work resolving certain cases of Conjecture \ref{conj:zimmerpadic}. 
Most prominently, Gonen Cohen \cite{GonenCohen}  used the method of \cite{BrownFisherHurtado2020} to show that every $C^1$-action of such an irreducible lattice on a $d$-dimensional manifold for $d$ below the maximal $k$-rank of the factors of the corresponding $k$-algebraic group has finite image.
Moreover, they show the same result when equality holds, and the action preserves a $C^1$-volume form. 


\subsection{Outline of the proof}


We now briefly describe the proof of Theorem \ref{thm:maintool}, from which we deduce Theorems \ref{thm:mainsurface}--\ref{thm:mainpadic} in \cref{sec:consequences}.
By the smoothing argument in \cref{sec:smoothing}, it will suffice to construct a continuous $\Gamma$-invariant Riemannian metric on all of $M$.

The main new ingredient is what we call an \emph{almost invariant random local metric configuration} or \emph{AIRLM} for short (see \cref{defn:AIRLM}).
Roughly speaking, we want to construct a sequence of laws on continuous local metrics that become almost invariant in Kakutani--Hellinger distance (see \cref{defn:KHdistance}).
The notion of an AIRLM was inspired by \cite[Lem 13.5]{RHW} which Rodriguez Hertz and Wang use to show that, for $n\geq 3$, a real-analytic action of a lattice in $\SL_n(\R)$ on a closed connected $n$-manifold has finite image if its derivative cocycle admits a measurable compact reduction with respect to an invariant Borel measure.
The lemma assumes the existence of a pointwise measurable family of smooth embeddings of $d$-dimensional balls of fixed radius $R$, $h_s:B_R^d\hookrightarrow M$, parametrized by an ergodic probability-preserving $\Gamma$-space $S$, such that $\gamma\cdot h_s=h_{\gamma\cdot s}$.
Upon reading this, we noticed that this hypothesis is equivalent to the existence of a $\Gamma$-invariant Borel probability measure on the space of smooth embeddings of $B_R^d$ into $M$, $\mathrm{Emb}^\infty(B_R^d,M)$, with $\Gamma$ acting by postcomposition.
This is part of the reason we started to consider local metric configurations and measures on them.
Even though this was inspired by \cite[Lem 13.5]{RHW}, our proof takes a very different approach and does not rely on any results from \cite{RHW}.

With this in mind, for a general linear cocycle, \cref{thm:mainmain} will show that an AIRLM gives a continuous invariant metric on an open set meeting $\supp\mu$.
For the derivative cocycle, we will construct an AIRLM from the measurable invariant metric and show how to obtain a metric on all of $M$ using it.
This is the content of \cref{cor:deriv}.
We now describe these results in more detail.

Let $\mu$ be the $\Gamma$-invariant Borel probability measure on $M$ from the hypotheses of \cref{thm:maintool}.
Our starting point is that the $\mu$-measurable invariant metric gives us a $\Gamma$-invariant probability measure $\what\nu$ on the frame bundle lifting $\mu$.
Choose a frame $b$ with law $\what\nu$ and let $x$ be its base point on $M$.
We would like to use $b$ to produce a continuous local metric near $x$.
To see why such a choice might nearly respect the action, let $f=\alpha(\gamma)$ and use the frames $b$ and $D_xf\circ b$
to choose coordinates near $x$ and $f(x)$, respectively.
In these coordinates, $f$ has derivative equal to the identity at the origin.
To compare placing a local metric using $b$ and then pushing it forward by $f$ with placing the same metric using $D_xf\circ b$, we restrict the coordinate expression of $f$ to a ball of radius $t$ and rescale both source and target by $1/t$.
The resulting map converges to the identity as $t\to 0$.

For a fixed local metric, however, even a change of coordinates this close to the identity can produce a distinct metric, and the Dirac measures at the two metrics are then mutually singular.
We therefore seek a random local metric whose law changes little under small deformations. To construct it, we multiply the Euclidean metric on a model ball in $\R^d$ by a bump function and push the resulting metric forward by a random diffeomorphism of the ball (see \cref{sec:verifyingshaka}).
Using Khafizov's quasi-invariance theorem \cite{Kha}, credited to Shavgulidze therein, we choose the law of this diffeomorphism so that small, sufficiently smooth changes of coordinates have a small effect on the model law in Kakutani--Hellinger distance.
The regularity required of these changes of coordinates determines the threshold in \cref{thm:maintool}.

We now use a $\what\nu$-random frame $b$ to place a realization of the model near $x$ at scale $t$ and denote the resulting law by $\nu_t$.
Viewed in the transported frame $D_xf\circ b$, the image of the randomly chosen local metric under $f$ differs from the model by precisely the rescaled change of coordinates above.
Its effect on the model law tends to zero with $t$.
Since $b$ and $D_xf\circ b$ have the same distribution, averaging over frames gives almost invariance of the laws $\nu_t$.
Moreover, the model is positive definite at the origin almost surely, so the local metric placed at $x$ is positive definite there almost surely.
The sequence $\{\nu_t\}$ thus gives the desired AIRLM over $\supp\mu$.

We now describe how an AIRLM gives rise to a continuous invariant metric.
Almost invariance in Kakutani--Hellinger distance gives almost invariant unit vectors in a unitary representation, so Property (T) supplies an invariant law (IRLM) $\lambda$ on local metric configurations whose domains meet $\supp\mu$ almost surely.
This is where we adapt techniques introduced by \cite{Seydoux} and \cite[Lem 2.6]{KLZ}. In their work, they construct an absolutely continuous (or smooth) invariant measure for any $C^1$ perturbation of a $C^1$-action by a Property (T) group on a closed connected manifold preserving a smooth measure. We use the same mechanism to construct an IRLM $\lambda$ from an AIRLM, which we briefly explain here (see \cref{prop:spectralgap} for details). Fixing a Kazhdan pair $(Q,\epsilon)$, we first find a measure $\nu$ such that the Kakutani--Hellinger distance between $\gamma_*\nu$ and $\nu$ is smaller than $\epsilon$ for every $\gamma\in Q$. This in turn gives ``almost invariance.'' Using an appropriate unitary representation on the space of $L^2$ density functions, we can convert this into an almost invariant vector. By Property (T), this yields an invariant vector hence an invariant density and in turn an invariant measure.

For a vector bundle $E$ over $M$, we write such a configuration as a pair $(\phi,q)$, where $q$ is a continuous positive semidefinite form on $E$ and $\phi$ is a continuous cutoff that is positive at $x$ precisely when $q_x$ is positive definite.
Wherever the mean cutoff is positive, weighting by $\phi(x)$ gives a distribution of inner products on the fiber, $E_x$, over $x$.

The natural next step would be to average these inner products, but even the squared length of a single vector may have infinite mean so this is not possible.
In \cref{prop:openinvm}, we use the distribution to select a bounded neighborhood of the origin in each fiber.
These neighborhoods vary continuously with $x$ and the cocycle carries them equivariantly to one another.
Averaging over them will therefore give a continuous invariant metric wherever the mean cutoff is positive.

We now return to the derivative cocycle to explain how the proof of \cref{cor:deriv} gives an invariant Riemannian metric on all of $M$.
If the derivative action preserves a probability measure on tangent frames over a closed $\Gamma$-invariant set $F\subseteq M$, we can use these frames to place the same random local metrics as before.
This gives an AIRLM over $F$ and hence a continuous invariant Riemannian metric on an open set meeting $F$.
A countable convex combination of the corresponding laws then gives a single continuous invariant metric on the union $U$ of these open sets.

If $\partial U$ were nonempty, the invariant Riemannian metric on $U$ would give invariant probability measures on tangent flags based arbitrarily close to $\partial U$.
Compactness of the flag bundle gives a limiting invariant probability over $\partial U$ (see \cref{sec:extensiontoM}).
Since the stabilizer of a full flag is amenable, another application of Property (T) gives an invariant probability on frames there (see \cref{abstractlift}). Taking $F=\partial U$ would then produce an open subset of $U$ meeting $\partial U$, a contradiction.
Therefore $U=M$ by connectedness and the continuous Riemannian metric is defined on all of $M$.


\bigskip\noindent \textbf{Acknowledgments:} 
Lee is partially supported by the KIAS Individual Grant (HP104101) via the June E Huh Center for Mathematical Challenges at Korea Institute for Advanced Study. 
Lee is also grateful to the hospitality of Northwestern University, where he resided while this paper was drafted.
Lee is indebted to Aaron Brown, Danijela Damjanovi\'c, David Fisher, Sebastian Hurtado, Thang Nguyen, Federico Rodriguez Hertz, Ralf Spatzier,  Kurt Vinhage, and Amie Wilkinson, who taught him about higher-rank group actions and the Zimmer program and with whom he has enjoyed discussing math over the years.
Lee would also like to thank Sang-hyun Kim, Kathryn Mann, Karin Melnick, Vincent Pacestaing, and Zhiren Wang for useful conversation related to problems surrounding this paper.
Miller is partially supported by NSF grant DMS--2405264/2630020.


\bigskip\noindent \textbf{AI Disclosure:} 
The authors have been working periodically on Zimmer's surface conjecture (Conjecture \ref{conj:zimmersurface}) since 2019. 
Upon seeing the (very) recent preprint of Rodriguez Hertz and Wang, specifically \cite[\S 13]{RHW}, we discovered the final idea required to give a complete proof of that conjecture and, moreover, that the proof did not require a dimension restriction, which resulted in Theorem \ref{thm:maintool} and its corollaries.
The proof is entirely human-developed and human-written. 
During the writing process, LLM tools were used in exactly two ways: first, to understand the proof of \cite[Thm 13.6]{RHW} and its interdependencies throughout \cite{RHW} and second, to find the relevant references for the proof.
We suspect the regularities in Theorem \ref{thm:maintool} will quickly be improved by an LLM-assisted search of the existing literature, however, we did not pursue this herein.
After the writing process was complete, the authors used LLM tools one final time to help check the draft for errors, which did not result in substantial revisions.


\section{Background}


\subsection{Property (T) groups}\label{backT}

We now collect some facts about Property (T) groups as defined by Kazhdan \cite{Kazhdan} that we will need in the sequel. 
Recall that such a group is described by the following.

\begin{definition}\label{rem:Tpair}
Suppose that $\Gamma$ is a second countable Hausdorff group.
Then we say that $\Gamma$ has \emph{Kazhdan's Property (T)}, or simply Property (T), if there exists a compact $Q\subseteq \Gamma$ and an $\epsilon>0$ such that every strongly continuous $\Gamma$-unitary representation $(\pi,V)$ with a unit vector $\xi\in V$ satisfying 
$$\sup_{q\in Q}\|\pi(q)\xi-\xi\|<\epsilon,$$
has a non-zero invariant vector.
In the sequel, we refer to $(Q,\epsilon)$ as a \emph{Kazhdan pair} for $\Gamma$.
\end{definition}

Important examples include higher-rank real lattices in semisimple Lie groups with no rank $1$ factors as well as their ambient Lie groups, lattices in $\Sp(n,1)$ and $\mathrm{F}_4^{-20}$ and their ambient Lie groups, automorphism groups of free groups of sufficiently higher rank, many groups acting on affine buildings such as $\widetilde{A}_2$ lattices, a positive density of random hyperbolic groups in Gromov's model, and so on.
Property (T) has vast implications for the structure of such groups and we refer the reader to \cite{BHV} for a thorough introduction to the topic.

Recall that a locally compact group is \emph{amenable} if it admits a left-invariant mean.
There are several equivalent conditions to this but the one we will require in the sequel is that $G$ has almost invariant vectors in its left regular representation. 
More explicitly, for every compact $K\subseteq G$ and every $\epsilon>0$, there is a unit vector $\psi\in L^2(G,dm_G)$, where $dm_G$ is a Haar measure on $G$, for which 
$$\sup_{g\in K}\|g\cdot \psi-\psi\|_{L^2(G,dm_G)}<\epsilon.$$
Recall here that the action is given by $(g\cdot \psi)(h)=\psi(g^{-1}h)$ for $g,h\in G$.
Note that a group which is both amenable and has Property (T) is necessarily compact \cite[Thm 1.1.6]{BHV}.


\subsection{Kakutani--Hellinger distance}\label{backH}


In order to utilize Property (T),  we define a distance between two measures in $L^{2}$ space called the Kakutani--Hellinger distance.
We will be brief herein but  standard properties of this distance can be found in the literature, such as \cite[\S 9]{Shiryaev2016}.


\begin{definition}\label{defn:KHdistance}
Let $Z$ be a standard Borel space. Let $\nu_1$ and $\nu_2$ be Borel probability measures on $Z$ and choose a Borel probability measure $\nu$ with $\nu_1\ll \nu$ and $\nu_2\ll\nu$. Then the \emph{Kakutani--Hellinger distance} between $\nu_1$ and $\nu_2$ is defined by the formula
\[\Hcal(\nu_1,\nu_2)=\left\|\sqrt{\frac{d\nu_1}{d\nu}}-\sqrt{\frac{d\nu_2}{d\nu}}\right\|_{L^{2}(Z,\nu)}.\] 
Though we do not use it in the sequel, by considering the corresponding equivalence classes of half-densities, one can put a Hilbert space structure on $L^2(Z)$ for which the Kakutani--Hellinger distance is exactly the Hilbert space distance between the square-root half-densities.
\end{definition}


Note that there is always such a $\nu$ that satisfies $\nu_1\ll \nu$ and $\nu_2\ll\nu$, indeed, one can always take the measure $\nu=\frac{1}{2}\left(\nu_1+\nu_2\right)$.
Furthermore, it is straightforward to check that the Hellinger distance does not depend on the choice of $\nu$.

Let us record a few properties of the Kakutani--Hellinger distance that we will need in the sequel.
To describe these properties, we will assume that $Z$ is a standard Borel space and $\eta$, $\xi$ are probability measures on $Z$. 
\begin{enumerate}
\item The inequality
\[\left|\sqrt{\eta(A)}-\sqrt{\xi(A)}\right| \le \Hcal(\eta,\xi)\]
holds for any measurable subset $A$ in $Z$.
\item If $X$ is also a standard Borel space and $T:Z\to X$ is a measurable map then
\[\Hcal(T_*\eta, T_*\xi)\le \Hcal(\eta,\xi).\]
\item If $\{\eta_z\}_{z\in Z}$ and $\{\xi_z\}_{z\in Z}$ are two measurable families of Borel probability measures indexed by a standard probability space $(Z,\tau)$, then
\[\Hcal^2\left(\int_Z \eta_z d\tau(z), \int_Z \xi_z d\tau(z) \right) \le \int_{Z} \Hcal^2 (\eta_z,\xi_z) d\tau(z).\]
\item If $Z$ is also separable and metrizable, then $\Hcal$ is lower
semicontinuous with respect to the weak topology on the
space of Borel probability measures on $Z$.
\end{enumerate}


\subsection{Frames, flags, and cocycles}


In this subsection we define the various bundles we will need in the sequel and their associated group actions. 

First, we define the bundles.
We use $\Fr(E)$ to denote the $E$-frame bundle.
This is the bundle over $M$ whose fibers are given by \[\Fr(E)_x=\left\{b_x:V\to E_x \mid b_x \textrm{ is a linear isomorphism } \right\}.\]
Similarly, we use $\Fcal(E)$ to denote the complete $E$-flag bundle over $M$, whose fibers are given by
\[\Fcal(E)_x = \{W_0< W_1< \dots < W_k =E_x \mid \dim W_i=i\},\]
where $k=\rank(E)$.
If $P<\GL(V)$ denotes the subgroup of upper triangular matrices, then the bundle $\Fcal(E)$ can be written as the quotient $\Fcal(E)=\Fr(E)/P$.

Now let $\Gamma$ be a topological group and let $\alpha:\Gamma\to \Diff^r(M)$ define an action on a closed connected manifold $M$.
Let $V=\Rbb^k$ equipped with the standard Euclidean inner product and let $E$ be a continuous vector bundle over $M$ with rank $k$. 
Let $\Acal:\Gamma\times E\to E$ be a continuous linear cocycle over $\alpha$, that is, for every $\gamma_1,\gamma_2\in \Gamma$ and $x\in M$, the map $\Acal(\gamma,x):E_x\to E_{\alpha(\gamma)(x)}$ is an invertible linear map which satisfies
\[\Acal(\gamma_1\gamma_2,x)=\Acal(\gamma_1,\alpha(\gamma_2)(x))\circ \Acal(\gamma_2,x).\] 
When $r\ge 1$, one of the most important examples of such a cocycle is the derivative cocycle $D\alpha:\Gamma\times TM\to TM$ defined by $D\alpha(\gamma,x)=D_x\alpha(\gamma)$.

When the $\Gamma$-action on $M$ preserves a measure $\mu$, we get a measurable trivialization of any bundle $E$ over $M$ with fiber $V$, denoted by $E\simeq_{\mu} M\times V$.
We say that the bundle has a \emph{measurable compact reduction} if there exists a measurable family $\{b_x:V\to E_x\}_{x\in M}$ on a $\mu$-conull set of $M$, a compact group $K\subset\GL(V)$, and a measurable cocycle 
$\kappa:\Gamma\times M\to K$ such that \[\Acal(\gamma,x)b_x =b_{\alpha(\gamma)(x)} \kappa(\gamma,x).\] 
Such a reduction gives a $\mu$-measurable family $\{g_x\}_{x\in M}$ of inner products on $E$ such that $b_x^*g_x$ is the standard Euclidean inner product. 

There is a natural $\Gamma$-action on each of these bundles induced by $\alpha$ as follows.
Given $(x,b_x:V\to E_x)\in \Fr(E)$, we define
\[\gamma\cdot (x,b_x)=(\alpha(\gamma)(x),\Acal(\gamma,x)b_x),\]
and similarly given $(x,\Fcal_x)\in \Fcal(E)$, we define
\[\gamma\cdot (x,\Fcal_x)=(\alpha(\gamma)(x), \Acal(\gamma,x)\Fcal_x),\]
where the action is on each step of the filtration.
The latter preserves the full flag since invertible linear maps send a full flag to a full flag.

Throughout the paper, if $F\subseteq M$ is a $\Gamma$-invariant subset of $M$, then we will write $E\restrict F$ to denote the pullback of $E$ over $F$ or, equivalently, the restriction of the base to $F$.


\section{Statement of the main theorems}\label{sec:mainthm}


Throughout, we always use $\mu$ to denote the Borel probability measure on $M$ preserved by the $\Gamma$-action.
We will always use $\nu$ to denote a hypothetical invariant measure on a closed $\Gamma$-invariant set $F\subseteq M$, and when we lift it to the frame bundle, we use $\what{\nu}$.
Finally, when describing $\Gamma$-invariant measures on the space of local metric configurations, we will use $\lambda$.

Even though all of the main theorems in the introduction consider countable discrete groups, we prove the main theorem for general second countable Hausdorff groups with Property (T).
We are primarily interested in the case where there is an invariant measure and the cocycle has measurable compact reduction.

In order to state the main theorem for general cocycles, we need to introduce one more assumption about the existence of an almost invariant measure on the space of local metric configurations. 
To this end, given the bundle $E$ over $M$, let us first define the space of \emph{local metric configurations} by the set

\begin{equation}\label{eqn:Xdefn}\Xsc_E
=\left\{(\phi,q)\in C^{0}(M,[0,1])\times C^{0}(M,\textrm{Sym}^{2}E^{*})~\middle|~
\begin{gathered}
    q_x\ge 0,\\
    \phi(x)>0\iff q_x>0
\end{gathered}
\quad\forall x\in M
\right\}.
\end{equation}
As $\Xsc_E$ has a standard Borel structure it will make sense to talk about measures on this space.
The group $\Gamma$ acts naturally on $\Xsc_E$ by 
\[(\gamma\cdot\phi)(x)=\phi(\alpha(\gamma^{-1})(x)),\]
on the first factor and
\[ (\gamma\cdot q)_x(v,w)=q_{\alpha(\gamma^{-1})(x)}\left(\Acal(\gamma^{-1},x)(v),\Acal(\gamma^{-1},x)(w)\right),\]
on the second.
For any closed $\Gamma$-invariant set $F\subseteq M$, we may define
\[E_F = \left\{(\phi,q)\in \Xsc_E ~\middle|~ \max_{x\in F} \phi(x)>0\right\},\]
and from the formulas above one checks that $E_F$ is $\Gamma$-invariant as well.
Fix a Kazhdan pair $(Q,\epsilon)$ for $\Gamma$, then the following definition will play a central role throughout the paper.


\begin{definition}\label{defn:AIRLM}
If $F\subseteq M$ is a closed $\Gamma$-invariant set, then we say that $E\restrict{F}$ has an \emph{almost invariant random local metric configuration (AIRLM)} if there exists a sequence of Borel probability measures $\{\nu_t\}_{t^{-1}\in \N}$ on $\Xsc_E$ such that
\begin{enumerate}
    \item for each $t$, $\nu_t(E_F)=1$,
    \item for each $t$, $\lim_{\gamma\to e}\Hcal(\gamma_*\nu_t,\nu_t)=0$, and
    \item $\lim_{t\to 0}\sup_{\gamma\in Q} \Hcal (\gamma_*\nu_t,\nu_t)=0$,
\end{enumerate}
where $e$ is the identity element in $\Gamma$ and $\Hcal$ is the Hellinger distance from \cref{defn:KHdistance}.
\end{definition}


We are ready to state the main result for general cocycles assuming the existence of an almost invariant random local metric configuration.


\begin{restatable}{theorem}{mainmain}\label{thm:mainmain}
Let $\Gamma$ be a second countable Hausdorff group with Property (T) and let $\alpha:\Gamma\to \Diff^1_\mu(M)$ be a continuous homomorphism, where $M$ is a closed connected manifold and $\mu$ is a Borel probability measure. 
Moreover, let $E$ be a continuous vector bundle over $M$ of rank $d$ and $\calA:\Gamma\times E\to E$ be a linear cocycle over $\alpha$.

Let $F=\supp\mu$ and assume that $E\restrict{F}$ has an AIRLM.
Then there exists a nonempty open set $U\subseteq M$ with $U\cap \supp\mu\neq\emptyset$ and a continuous metric $h$ on $E\restrict{U}$ which is $\Acal$ invariant, that is, \[h_{x}(u,v)=h_{\alpha(\gamma)(x)}(\Acal(\gamma,x)u,\Acal(\gamma,x)v).\] 
Moreover, if either
    \begin{enumerate}
        \item $\supp(\mu)=M$ and $\mu$ is $\Gamma$-ergodic, or
        \item the $\Gamma$-action has a dense orbit on $M$,
    \end{enumerate}
then $U=M$.
\end{restatable}


Note that full support of $\mu$ alone does not make $U$ dense in $M$.
Also, in many interesting cases we only need to assume the existence of an invariant measure with measurable compact reduction.
For instance, if we further assume higher regularity for the action of the derivative cocycle, we can indeed find an invariant continuous metric all of $M$. 
This is the content of the following, where the reason for the appearance of $r_0(d)$ will be described in \cref{rem:r0}.


\begin{restatable}{theorem}{derivthm}\label{cor:deriv}
Let $\Gamma$ be a second countable Hausdorff group with Property (T) and let $\alpha:\Gamma\to \Diff^r_\mu(M)$ be a continuous homomorphism, where $M$ is a closed connected manifold and $\mu$ is a Borel probability measure.
Assume that $r\ge r_0(d)$, where $r_0(d)$ is defined in Theorem \ref{thm:maintool}.
If the $\Gamma$-action on $M$ preserves a Borel probability measure $\mu$ for which $TM$ has measurable compact reduction for the derivative cocycle $D\alpha$, then there is a continuous Riemannian metric $h$ on all of $M$ that is $\Gamma$-invariant.
\end{restatable}



\section{Ergodic theory of Property (T) group actions}


In this section, we collect a couple of results about the relation of Property (T) group actions with ergodic theory, namely \cref{abstractlift,prop:spectralgap}.
\cref{abstractlift} shows that for $H$-principal bundles $E$ over $Z$, if $H$ is amenable and $\Gamma$ is a Property (T) group, then any invariant measure on $Z$ can be lifted to $E$.
In the proof of \cref{cor:deriv}, this will be used to spread out a $\Gamma$-invariant metric on an open set to the whole manifold.
\cref{prop:spectralgap} will be used to convert almost invariant measures into invariant ones. 
In the sequel, this will be used to extract an invariant measure $\lambda$ on the space of local metric configurations from the existence of an almost invariant random local metric configuration. 


\begin{proposition}\label{abstractlift}
Let $Z$ be a locally compact second countable Hausdorff space and $E\to Z$ be a locally trivial principal $H$-bundle, where $H$ is an amenable, locally compact second countable Hausdorff group.
Suppose that $\Gamma$ has Property (T) and acts continuously on $E$ by principal bundle automorphisms.
If there is a $\Gamma$-invariant probability measure $\nu$ on $Z=E/H$, then there is a $\Gamma$-invariant probability measure $\what\nu$ on $E$.  
\end{proposition}


\begin{proof}
Fix a measurable section $s:Z\to E$, which we write as $z\mapsto s_z\in E_z$. 
Then we obtain a $\nu$-measurable trivialization $Z\times H\simeq_{\nu} E$ via the map $(z,h)\mapsto s_zh$.

As $\Gamma$ acts on $E$ by bundle automorphisms, we may find a measurable cocycle $c:\Gamma\times Z\to H$ such that
\[\gamma(s_zh)=s_{\gamma\cdot z}c(\gamma,z)h,\]
for $\gamma\in \Gamma$, $z\in Z$, and $h\in H$. Since $H$ is lcsc, let us fix a left Haar measure $dh$ on $H$ and define a $\sigma$-finite measure on $E$ via the formula
\[d\wtd{\nu}(z,h)= dhd\nu(z).\]
As $\nu$ is $\Gamma$-invariant, $\wtd\nu$ is similarly a $\Gamma$-invariant, $\sigma$-finite measure on $E$. 
By continuity of the $\Gamma$-action and the fact that $\wtd\nu$
is Radon, the induced unitary representation on $L^2(E,\wtd\nu)$
is strongly continuous.

Let $(Q,\epsilon)$ be a Kazhdan pair for $\Gamma$ as in \cref{rem:Tpair}. Fix $\delta>0$ sufficiently small so that $\delta^{2}+4\delta<\epsilon^2$.
Then there is a compact set $K\subseteq H$ such that
\begin{equation}\label{eqn:nudelta}
\nu(\{z\mid c(\gamma,z)\notin K\})<\delta,
\end{equation}
for all $\gamma\in Q$. 
Indeed, choose a compact set $L\subseteq E$ with
$\nu(\{z\mid s_z\notin L\})<\delta/2$.
By properness of the principal $H$-action
\[
K=\{h\in H\mid Lh\cap QL\neq\emptyset\},
\]
is compact. By $\Gamma$-invariance of $\nu$, for each $\gamma\in Q$,
both $s_z$ and $s_{\gamma\cdot z}$ lie in $L$ outside a set of measure
less than $\delta$, in which case $c(\gamma,z)\in K$.
Therefore Equation \eqref{eqn:nudelta} holds.

On the other hand, since $H$ is amenable there is an almost invariant vector in the left regular representation.
More precisely, there is a vector $\psi\in L^2 (H,dh)$ for which $\|\psi\|_{L^{2}(H,dh)}=1$ and
$$\sup_{h\in K}\|h\cdot \psi-\psi\|_{L^2(H,dh)}<\delta.$$
We now use this to construct almost invariant vectors for the $\Gamma$-action on $L^2(E,\wtd{\nu})$.

To this end, define $D(h)= \|h\cdot \psi-\psi\|_{L^{2}(H,dh)}$ for $h\in H$ and note that $D(h) \le 2$ for all $h\in H$ and $D(h)<\delta$ for all $h\in K$.
Set $v(s_zh)=\psi(h)$. 
Under the fixed $\nu$-measurable trivialization from the beginning of the proof, one can equivalently write $v(z,h)=\psi(h)$.
A straightforward computation shows that $\|v\|_{L^{2}(E,\wtd\nu)}=1$.
Consequently, if $\gamma\in Q$, it follows that
\begin{align*}
\|\gamma\cdot v-v\|_{L^{2}(E,\wtd\nu)}^{2} &= \int_{E} \|v(\gamma^{-1}(s_zh))-v(s_zh)\|^{2}dh d\nu(z) ,\\
& =\int_{E} \|v(s_{\gamma^{-1}\cdot z}c(\gamma^{-1},z)h)-v(s_zh)\|^2 dh d\nu(z),\\
&=\int_{E}\|\psi(c(\gamma^{-1},z)h)-\psi(h)\|^{2}dhd\nu(z), \\
&= \int_{E}\|\psi(c(\gamma,\gamma^{-1}\cdot z)^{-1}h)-\psi(h)\|^{2} dh d\nu(z),\\
&=\int_{Z} D(c(\gamma,\gamma^{-1}\cdot z))^{2} d\nu(z)=\int_{Z}D(c(\gamma,z))^{2}d\nu(z),\\
&=\int_{\{z~\!\!\mid~\!\! c(\gamma,z)\notin K\}}D(c(\gamma,z))^{2}d\nu(z)+\int_{\{z~\!\!\mid~\!\! c(\gamma,z)\in K\}}D(c(\gamma,z))^{2}d\nu(z),\\
& \le 4\delta +\delta^2 < \epsilon^2.
\end{align*}
As $(Q,\epsilon)$ is a Kazhdan pair, Property (T) gives a non-zero invariant vector $w\in L^{2}(E,\wtd\nu)$.
Such an invariant vector gives rise to the requisite measure $\what\nu$ via the formula
\[d\what\nu=\frac{|w|^2}{\|w\|_{L^{2}(E,\wtd\nu)}^{2}} d\wtd\nu. \]
In particular, since $w\in L^{2}(E,\wtd\nu)$ is a $\Gamma$-invariant vector, $\what\nu$ is a $\Gamma$-invariant probability measure on $E$. This completes the proof. \end{proof}


We now turn to the spectral gap argument of \cref{prop:spectralgap}.
The general statement below is an abstract adaptation of the first step of the proof in \cite{Seydoux} and \cite[Lem 2.6]{KLZ}. We give the proof for the reader's convenience.


\begin{proposition}\label{prop:spectralgap}
Let $\Gamma$ be a second countable Hausdorff group with Property (T) and let $(Q,\epsilon)$ be a Kazhdan pair.
Suppose that $\Gamma$ acts measurably on a standard Borel space $Z$.
If a Borel probability measure $\nu$ on $Z$ satisfies both
\[\sup_{\gamma\in Q}\Hcal(\gamma_* \nu , \nu ) <\epsilon, \quad \textrm{ and } \quad \lim_{\gamma\to e}\Hcal(\gamma_*\nu,\nu)=0,\]
then there is a $\Gamma$-invariant Borel probability measure $\nu_0$ on $Z$. 
Furthermore, one can find $\nu_0$ as above such that if $Z_0$ is a measurable $\Gamma$-invariant set with $\nu(Z_0)=1$, then $\nu_0(Z_0)=1$ as well.
\end{proposition}


\begin{proof}
Since $\Gamma$ is second countable it has a countable dense subgroup, which we denote by $\Delta$.
Set
\[\tau=\sum_{\delta\in \Delta} c_{\delta}\delta_*\nu,\]
with constants $c_\delta>0$ for which $\sum c_\delta=1$. 
We claim that $\tau$ is $\Gamma$-quasi-invariant, which is to say that $\gamma_*\tau\sim \tau$ for all $\gamma\in \Gamma$.

To this end, let $A\subseteq Z$ be a measurable set for which $\tau(A)=0$.
Then for every $\gamma\in\Gamma$, countable density implies that $\gamma$ can be approximated by a sequence of elements $\{\delta_j\}$ in $\Delta$ and moreover
$$\lim_{j\to \infty}\Hcal((\delta_j^{-1}\gamma)_*\nu,\nu)=0,$$
as $\delta_j^{-1}\gamma\to e$, where $e$ is the identity element in $\Gamma$.
Combining this with the fact that
$$\sqrt{\gamma_*\nu(A)}=\left|\sqrt{\gamma_*\nu(A)}-\sqrt{(\delta_j)_*\nu(A)}\right|\le \Hcal(\gamma_*\nu,(\delta_j)_*\nu)=\Hcal((\delta_j^{-1}\gamma)_*\nu,\nu),$$ 
shows  that $\gamma_*\nu\ll\tau$ for every $\gamma\in\Gamma$.
It follows that
\[ \gamma_*\tau =\sum_{\delta\in\Delta}c_\delta(\gamma\delta)_*\nu\ll\tau\] for every $\gamma\in \Gamma$.
Using the same argument with $\gamma^{-1}$, we get $\gamma_*\tau\sim\tau$, so $\tau$ is $\Gamma$-quasi-invariant.
Consequently, for $f\in L^2(Z,\tau)$ and $\gamma\in\Gamma$ the formula 
\[(\pi(\gamma)f)(x)= \sqrt{\frac{d\gamma_*\tau}{d\tau}(x)}\,f(\gamma^{-1}\cdot x),\]
defines a homomorphism $\pi:\Gamma\to\Ucal(L^2(Z,\tau))$.

Let $v=\sqrt{\frac{d\nu}{d\tau}}$ and let $V$ be the smallest closed vector subspace spanned by $\{\pi(\gamma)(v)\mid\gamma\in\Gamma\}$ in $L^2(Z,\tau)$.
Then $V$ is a closed $\pi(\Gamma)$-invariant subspace and $\|v\|_{L^2(Z,\tau)}=1$. Moreover,
\[\pi(\gamma)v=\sqrt{\frac{d\gamma_*\nu}{d\tau}},\]
so that $\|\pi(\gamma)v-v\|_{L^2(Z,\tau)}=\Hcal(\gamma_*\nu,\nu)$.
We can easily see that the restriction of $\pi$ to $V$ is strongly continuous. Indeed, for every fixed $\gamma_2\in\Gamma$, unitarity gives
\begin{align*}
    \|\pi(\gamma_1)\pi(\gamma_2)v-\pi(\gamma_2)v\|_{L^2(Z,\tau)}
    &=\|\pi(\gamma_2^{-1}\gamma_1\gamma_2)v-v\|_{L^2(Z,\tau)}\\
    &=\Hcal((\gamma_2^{-1}\gamma_1\gamma_2)_*\nu,\nu)
      \rightarrow 0,
\end{align*}
as $\gamma_1\to e$ by the second hypothesis.
Thus the orbit map is continuous at the identity for every vector in the vector subspace spanned by $\{\pi(\gamma)v\mid \gamma\in \Gamma\}$.
Since this span is dense in $V$ and each $\pi(\gamma)$ is unitary, the same holds for every vector in $V$.

The first hypothesis therefore gives
\[\sup_{\gamma\in Q}\|\pi(\gamma)v-v\|_{L^2(Z,\tau)}=\sup_{\gamma\in Q}\Hcal(\gamma_*\nu,\nu)<\epsilon.\]
Hence, Property (T) for $\Gamma$ yields a non-zero $\Gamma$-invariant vector $w\in L^{2}(Z,\tau)$. Then, as in the proof of \cref{abstractlift}, defining a measure via
$$\nu_0=\frac{|w|^2}{\|w\|_{L^{2}(Z,\tau)}^{2}}~\tau,$$ 
gives a $\Gamma$-invariant Borel probability measure on $Z$.
By the construction, if $\nu(Z_0)=1$, then each summand of $\tau$ has full measure on $Z_0$ and therefore  $\nu_0(Z_0)=1$, as required.
\end{proof}



\section{The proof of Theorem \ref{thm:mainmain}}\label{sec:AIRLMexistence}
In this section, we prove \cref{thm:mainmain}, which we restate for the reader's convenience.


\mainmain*

We begin by noting that as a direct consequence of \cref{prop:spectralgap}, we can find a $\Gamma$-invariant measure on $\Xsc_E$ from the existence of an almost invariant random local metric configuration.

\begin{lemma}\label{cor:invmeasurec}
Under the assumptions of \cref{thm:mainmain},  there is a $\Gamma$-invariant probability measure $\lambda$ on $\Xsc_E$ with $\lambda(E_F)=1$.
\end{lemma}

We now show that the invariant random local metric configuration $\lambda$ provides the desired continuous invariant metric.


\begin{proposition}\label{prop:openinvm}
Let $\Gamma$ be a second countable Hausdorff group and let $\alpha:\Gamma\to \Diff^1(M)$, where $M$ is a closed connected manifold.
Let $E$ be a continuous vector bundle over $M$ and $\Acal$ be a continuous linear cocycle on $E$. 

Assume that there is a $\Gamma$-invariant probability measure $\lambda$  on $\Xsc_E$ with $\lambda(E_F)=1$ and set
\[\Phi_\lambda(x)=\int_{\Xsc_E}\phi(x)d\lambda(\phi,q),\quad U_\lambda=\{x\in M\mid \Phi_\lambda(x)>0\}.\]
Then $\Phi_\lambda$ is a continuous nonnegative $\Gamma$-invariant function and $E\restrict{U_\lambda}$ admits an $\Acal$ invariant continuous $E$-metric $h$.
\end{proposition}


\begin{proof}

As $\phi$ is continuous with values between $0$ and $1$, the dominated convergence theorem shows that $\Phi_\lambda$ is continuous as well.
Moreover, one computes that
\[\Phi_\lambda(\alpha(\gamma)(x))=\int \phi(\alpha(\gamma)(x))d\lambda(\phi,q)=\int (\gamma^{-1}\cdot\phi)(x)d\lambda(\phi,q)=\Phi_\lambda(x),\]
since $\lambda$ is $\Gamma$-invariant.
Therefore $\Phi_\lambda$ is $\Gamma$-invariant and hence $U_\lambda$ is open and $\Gamma$-invariant as well.


Now fix $x\in U_\lambda$ and define a probability on $\Xsc_E$ by
\[d\lambda_x (\phi,q)=\frac{\phi(x)}{\Phi_\lambda(x)}d \lambda(\phi,q).\]
Then $\Gamma$-invariance of $\Phi_\lambda$ shows that $\lambda_x$ is $\Gamma$-equivariant, that is, $\lambda_{\alpha(\gamma)(x)}=\gamma_*\lambda_x$.
Moreover, 
$$\int_{\Xsc_E} 1~\!d\lambda_x (\phi,q)=1.$$

Recall from Equation \eqref{eqn:Xdefn} that for $(\phi,q)\in \Xsc_E$ if $\phi>0$, then $q$ is positive definite by definition.
Moreover, this holds for $\lambda_x$-almost every $(\phi,q)$.
Indeed, if $N_x=\{(\phi,q)\mid \phi(x)=0\}$, then 
\[\lambda_x(N_x)=\int_{N_x} \frac{\phi(x)}{\Phi_\lambda(x)}d\lambda(\phi,q)=0.\]
Consequently we can consider $\lambda_x$ to be a law of inner products $q_x$ in $E_x$.
To avoid integrability issues, we consider the truncated function
\[
Q_x(v)=\int\min\{q_x(v,v),1\}d\lambda_x(\phi,q)=\int \frac{\phi(x)}{\Phi_{\lambda}(x)}\min\{q_x(v,v),1\} d\lambda(\phi,q),
\]
for $v\in E_x$.
We then use $Q_x$ to find a $\Gamma$-equivariant, bounded, star-shaped, and origin-symmetric domain centered at $0$, which we call $S_x$, that varies continuously with $x$.
Recall that a domain $D$ is origin-symmetric if $v\in D$ if and only if $-v\in D$.
We then adapt the construction of the Binet--Legendre metric from Finsler geometry to turn integration over $S_x$ into the requisite inner product (see \cite{MatveevTroyanov2012} for instance). 

To this end, first note that dominated convergence shows that the map 
\[(x,v)\mapsto Q_x(v),\]
is continuous in $x$ and $v$.
Moreover, for $t\in\R_{\ge 0}$ write
\[ Q_x(tv)=\int\min\{t^{2}q_x(v,v),1\} d\lambda_x(\phi,q),\]
then dominated convergence again implies that $Q_x(tv)$ is non-decreasing as a function of $t$ since $q_x>0$ for $\lambda_x$-almost every $(\phi,q)$.
Moreover, for $v\neq 0$, yet another application of dominated convergence shows that 
\[\lim_{t\to\infty}Q_x(tv)=1.\]
Define 
\[ S_x=\left\{v\in E_x ~\middle|~ Q_x(v)\le \frac{1}{2}\right\},\]
then we claim that $S_x$ is a closed, bounded, star-shaped, and origin-symmetric domain centered at $0$ which is continuous in $x$.
Indeed, by the properties above we only need to check continuity.
This essentially follows from the joint continuity of $Q_x(v)$ but we give the proof for the reader's convenience.

Consider a local trivialization of $E$ on a small neighborhood $\Ocal$ of $x$ so that $E\restrict{\Ocal}= \Ocal\times V$.
Let $S^{d-1}$ be the unit sphere in $V$, then continuity supplies a unique $r(x,v)\in\Rbb_{>0}$ for which $Q_x(r(x,v)v)=1/2$.
As $Q_x(r(x,v)v)<1$, near $r(x,v)$, $Q_x(tv)$ is locally strictly increasing in $t$.
In particular, for all sufficiently small $\epsilon>0$
\[Q_x((r(x,v)-\epsilon)v)<\frac{1}{2}<Q_x((r(x,v)+\epsilon)v).\]
Again by joint continuity, 
for each $\epsilon>0$, if $(y,w)\in \Ocal\times S^{d-1}$ is sufficiently close to $(x,v)$, then $r(y,w)\in (r-\epsilon,r+\epsilon)$.
It follows that
$$S_x=\{rv\mid v \in S^{d-1}, 0\le r\le r(x,v)\},$$
and the right-hand side varies continuously in $x$.
Moreover, one can readily check that $S_x$ is $\Gamma$-equivariant, that is, $S_{\alpha(\gamma)(x)}=\Acal(\gamma,x)S_x$.
Indeed, this equivariance is immediate if one shows that
\begin{equation}\label{eq:Qeq} Q_{\alpha(\gamma)(x)}(\Acal(\gamma,x)(v))=Q_{x}(v).\end{equation}
However this follows essentially by definition since the $\Gamma$-action on $C^{0}(M,\textrm{Sym}^{2}E^*)$ gives that
$$q_x(v,v)=(\gamma\cdot q)_{\alpha(\gamma)(x)}(\Acal(\gamma,x)(v),\Acal(\gamma,x)(v)).$$
Therefore
\[\min\{q_x(v,v),1\}=\min\{(\gamma\cdot q)_{\alpha(\gamma)(x)}(\Acal(\gamma,x)(v),\Acal(\gamma,x)(v)),1\}.\]
Since $\lambda_x$ is $\Gamma$-equivariant, Equation \eqref{eq:Qeq} holds.

We are now ready to construct a continuous invariant $E$-metric on $E\restrict{U_\lambda}$ using the domain $S_x$. 
Fix $x\in U_\lambda$, and again work in the local trivialization $E\simeq \Ocal\times V$.
Let $\textrm{Leb}_x$ be the normalized Lebesgue measure on $S_x$, that is, for any choice of Lebesgue measure $dv$ on $V$, define $\textrm{Leb}_x$ by
\[d\textrm{Leb}_{x}=\frac{1_{S_{x}}dv}{\int_{S_{x}} dv}.\]
The corresponding inner product will then be defined by dualizing
\[h^*_x(\eta_1,\eta_2)=\int_{S_x} \eta_1(v)\eta_2(v)d\textrm{Leb}_x(v),\]
for $\eta_1,\eta_2\in E^*$.
Note that the matrix coefficients of $h_x^*$ are continuous in $x$ since, in
polar coordinates, both the volume and the unnormalized second moments
of $S_x$ depend continuously on $r(x,-)$.
Moreover, note that $h^*_x$ is positive definite since $S_x$ contains an open neighborhood of $0$.

Fix $\gamma\in \Gamma$ and for notational convenience let us write $\Acal(\gamma,x)=A$.
As $S_{\alpha(\gamma)(x)}=A~\!\!S_x$ and $\textrm{Leb}_x$ is a normalized probability measure, the Jacobian cancels the normalization factor and therefore $\textrm{Leb}_{\alpha(\gamma)(x)}=A_*\textrm{Leb}_x$.
In particular, one obtains
\[h_{\alpha(\gamma)(x)}^*(\eta,\eta)=h_x^*(A^*\eta,A^*\eta),\]
where $A^*\eta=\eta\circ A$.
Define the associated dual unit ellipsoid $\Ecal^*_x$ by 
\[\Ecal^*_x=\left\{v\in E^*_x~\middle|~ h_{x}^{*}(v,v)\le 1\right\},\]
which will play the role of the unit ball in our cometric.
As $A^*:E_{\alpha(\gamma)(x)}^*\to E_{x}^*$ is an isomorphism, this dual ellipsoid is also equivariant, that is, $A^*\Ecal^*_{\alpha(\gamma)(x)}=\Ecal^*_x$. 
Let $J_x:E_x^*\to E_x$ be the isomorphism defined by
\[\eta_1(J_x(\eta_2))=h_x^*(\eta_1,\eta_2)\]
for $\eta_1, \eta_2\in E_x^*$, then the dual of the cometric $h_x^*$ is given by
\[h_x(v,w)= h_x^*(J_x^{-1}v,J_{x}^{-1}w),\]
for all $v,w\in E_x$. 
As $h^*_x$ is continuous in $x$, so too is the dual $h_x$.
Dualizing $\Ecal^*_x$ we obtain the associated unit ellipsoid via
$$\Ecal_x=\{v\in E_x\mid |\eta(v)|\le 1\textrm{ for all }\eta\in\Ecal_x^*\}.$$
Equivariance of the dual unit ellipsoid implies that $\Ecal_{\alpha(\gamma)(x)}=A\Ecal_x$.
One checks that
\[\sup_{\eta\in E_x^*\setminus\{0\} }\frac{|\eta(v)|^2}{h_x^*{(\eta,\eta)}}=h_x^{*}(J_x^{-1}v,J_x^{-1}v)=h_x(v,v),\]
from which it follows that
\[\Ecal_x=\{v\in E_x\mid h_x(v,v)\le 1\}.\]
Finally, for $t\ge 0$ write $t\Ecal_x=\{tv\mid v\in \Ecal_x\}$, then $A(t\Ecal_x)=t\Ecal_{\alpha(\gamma)(x)}$ which gives that $h_{\alpha(\gamma)(x)}(Av,Av)=h_{x}(v,v)$.
Hence it follows that
\[h_{\alpha(\gamma)(x)}(Av,Aw)=h_x(v,w),\]
for all $v,w\in E_x$, which shows that $h_x$ is a continuous, invariant metric, as we desired.
\end{proof}


We now have all of the ingredients we need to give a proof of \cref{thm:mainmain}.

\begin{proof}[Proof of \cref{thm:mainmain}]
Using \cref{cor:invmeasurec,prop:openinvm}, we know that there is a continuous $\calA$-invariant metric on $E\restrict{U_\lambda}$.
Note that we do not claim that $U_\lambda$ is nonempty yet. 
We now show $\mu(U_\lambda)>0$, which implies that $U_\lambda\cap \supp\mu\neq \emptyset$. In particular, this will show that $U_\lambda$ is nonempty. 

For each $(\phi,q)\in E_F$, there is some $x\in \supp\mu=F$ such that $\phi(x)>0$ by definition. Since $\phi$ is continuous with $\phi\ge0$, we have $\int_M \phi d\mu >0$. Therefore, it follows that
\[\int_M \Phi_\lambda d\mu=\int_{\Xsc_E} \int_{M} \phi(x)d\mu d\lambda(\phi,q)>0.\]
As $U_\lambda=\{\Phi_\lambda>0\}$, we have $\mu(U_\lambda)>0$ as well as $U_\lambda\cap \supp\mu\neq \emptyset$. 

Finally, the last two assertions in \cref{thm:mainmain} also follow immediately.
Indeed, if the action has a dense orbit then continuity and $\Gamma$-invariance force $\Phi_\lambda$ to be constant on $M$.
If $\mu$ is $\Gamma$-ergodic, then $\Phi_\lambda$ is constant $\mu$-almost everywhere and full support and continuity therefore give equality everywhere.
In either case, the constant is positive because $\mu(U_\lambda)>0$ and hence $U_\lambda=M$ as required.
\end{proof}


\section{The proof of Theorem \ref{cor:deriv}}



We now prove \cref{cor:deriv}, which gives the version of Theorem \ref{thm:mainmain} for derivative cocycles.

\derivthm*

Throughout the entirety of this section, we assume that $E=TM$.
There are two additional facts required for the proof of \cref{cor:deriv}, as compared to \cref{thm:mainmain}.
First, in \cref{sec:verifyingshaka}, we show the existence of an almost invariant random local metric configuration for the derivative cocycle. Second, in \cref{sec:extensiontoM}, we show that for the derivative cocycle we can actually find a continuous invariant $E$-metric over all of $M$, not merely the open set $U$ from \cref{thm:mainmain} in \cref{thm:wholeM}. Combining \cref{ShaKha,thm:wholeM}, we deduce \cref{cor:deriv} directly from \cref{thm:mainmain}.


\subsection{Existence of an AIRLM}\label{sec:verifyingshaka}


First we show that there is an almost invariant random local metric configuration for the derivative cocycle.
We work in the setting of \cref{cor:deriv}.
Let $\Gamma$ be a second countable Hausdorff group with Property (T) and let $\alpha:\Gamma\to \Diff^r_\mu(M)$ be a continuous homomorphism, where $M$ is a closed connected manifold, $\mu$ is a Borel probability measure, and $r\ge r_0(d)$.

If the $\Gamma$-action on $M$ preserves a Borel probability measure $\mu$ for which $TM$ has measurable compact reduction for the derivative cocycle $D\alpha$, then there is a compact group $K$ so that $D_x\alpha(\gamma)$ is measurably cohomologous to a $K$-valued cocycle via a measurable family of frames $\{b_x\}$. Taking $\what\nu$ to be the pushforward of $\mu\otimes\text{Haar}_K$ under the map $(x,k)\mapsto (x,b_x\circ k)$, where $\text{Haar}_K$ is the normalized probability Haar measure on $K$, one therefore obtains the following.


\begin{lemma}\label{HaarFrame}
In the setting of \cref{cor:deriv}, there is a $\Gamma$-invariant probability measure $\what\nu$ on $\Fr(TM)\restrict{\supp\mu}$ which projects to $\mu$. 
\end{lemma}


In the setting of \cref{cor:deriv}, we show that if $\Fr(TM)\restrict{F}$ admits such a $\Gamma$-invariant probability measure, then there is an AIRLM on $TM\restrict{F}$.

\begin{theorem}\label{ShaKha}
Retain the hypotheses of \cref{cor:deriv}. Let $F\subseteq M$ be a closed $\Gamma$-invariant set such that $\Fr(TM)\restrict{F}$ admits a $\Gamma$-invariant probability measure. Then, $TM\restrict{F}$ has an AIRLM. 
\end{theorem}


Combining \cref{HaarFrame,ShaKha}, one concludes using \cref{prop:spectralgap} that $TM\restrict{\supp\mu}$ has an AIRLM, hence there is a $\Gamma$-invariant measure $\lambda_F$ on $\Xsc_{TM}$ such that $\lambda_F(TM_F)=1$. Hence, by \cref{prop:openinvm}, there is a nonempty open set $U$ on $M$ that admits a $\Gamma$-invariant continuous Riemannian metric. From this, for instance, we could already immediately conclude \cref{cor:deriv} if we further assume that $\mu$ is fully supported and ergodic.


\subsubsection{Sufficient condition for an AIRLM}
We record and prove the standalone sufficient condition for the existence of AIRLM on $TM$. In particular, the following theorem implies \cref{ShaKha} directly. 


\begin{theorem}\label{ShaKhaabs}
Let $\Gamma$ be a second countable Hausdorff topological group with Kazhdan pair $(Q,\epsilon)$, and let $M$ be a
closed connected manifold of dimension $d\ge 1$. Set $ p=10\lfloor d/4\rfloor+9$ and let $\alpha:\Gamma\to\Diff^r(M)$ be a continuous homomorphism, where $r\ge p$ or $r=\infty$.

Let $F\subseteq M$ be a nonempty closed $\Gamma$-invariant set and let $\nu$ be a $\Gamma$-invariant Borel probability measure on $F$.
If there is a $\Gamma$-invariant Borel probability $\what\nu$ on $\Fr(TM)\restrict{F}$ that projects to $\nu$, then $TM\restrict{F}\to F$ has an AIRLM.
\end{theorem}


For the reader's convenience, we now recall the definition of an AIRLM. 
Recall that the space of \emph{local metric configurations} is the set
\begin{equation}\label{eqn:XTM}\Xsc_{TM}
=\left\{(\phi,q)\in C^{0}(M,[0,1])\times C^{0}(M,\textrm{Sym}^{2}TM^{*})~\middle|~
\begin{gathered}
    q_x\ge 0,\\
    \phi(x)>0\iff q_x>0
\end{gathered}
\quad\forall x\in M
\right\}.
\end{equation}
For any closed $\Gamma$-invariant set $F\subseteq M$, we define
\[TM_F = \left\{(\phi,q)\in \Xsc_{TM} ~\middle|~ \max_{x\in F} \phi(x)>0\right\},\]
which is $\Gamma$-invariant as well.
Then we say that $TM\restrict{F}$ has an \emph{AIRLM} if 
there exists a sequence of Borel probability measures $\{\nu_t\}_{t^{-1}\in \N}$ on $\Xsc_{TM}$ such that
\begin{enumerate}
    \item for each $t$, $\nu_t({TM}_F)=1$;
    \item for each $t$, $\lim_{\gamma\to e}\Hcal(\gamma_*\nu_t,\nu_t)=0$; and
    \item $\lim_{t\to 0}\sup_{\gamma\in Q} \Hcal (\gamma_*\nu_t,\nu_t)=0$
\end{enumerate}


Before giving the technical details for the proof of \cref{ShaKhaabs}, we briefly describe its sketch.
We first show that there is a random local metric configuration $\rho$ on a model Euclidean space with properties similar to those of an AIRLM. 
This is the content of \cref{ModelShaKha}.
Then, we push $\rho$ to an AIRLM on $TM\restrict{F}$ under the assumption that $\Fr(TM)\restrict{F}$ admits a $\Gamma$-invariant probability measure. Rescaled transport of $\rho$ will prove that the desired sequence $\{\nu_t\}$ is an AIRLM.

To prove \cref{ModelShaKha}, we use a result of Khafizov \cite{Kha}.
Recall that for a bounded domain $\Omega\subset\R^d$ and a positive integer $N$, $\Diff^N(\bar \Omega)$ denotes the set of homeomorphisms $h:\bar \Omega\to \bar\Omega$ such that $h$, $h^{-1}$ are $C^N$ on the interior $\Omega$ and their partials of orders up to $N$ extend continuously to the boundary. Note that by definition $h$ preserves the interior of $\bar\Omega$.


\begin{theorem}[Khafizov]\label{thm:Kha}
Let $\Omega\subset \Rbb^d$ be a bounded domain with smooth boundary. Let $m,k$ be positive integers with $m$ even, $2m>d$, and $2k\ge 3m-2$. Define $p=2k+2m+1$ and for any $f\in\Diff^p(\bar\Omega)$, let $L_f:\Diff^{2k}(\bar\Omega)\to \Diff^{2k}(\bar\Omega)$ denote the left translation $L_f(h)=f\circ h$. 

Then there exists a Borel probability measure $\Lambda$ on $\Diff^{2k}(\bar\Omega)$ such that $\Lambda$ is $L_f$-quasi-invariant for every $f\in \Diff^{p}(\bar\Omega)$ satisfying
\[\partial^{\beta}(f-id)(x)=0,\]
for all $x\in \partial\Omega$ and all $|\beta|\le p-2$.
Here, the boundary derivatives are the continuous extensions of the interior derivatives.
\end{theorem}


\begin{remark}\label{rem:r0}
We now explain the rationale for $r_0(d)=10\left\lfloor\frac{d}{4}\right\rfloor+9$ in the statements of \cref{thm:maintool,cor:deriv}.
When $d=\dim M$, in order to utilize \cref{thm:Kha}, we need the action $\alpha$ to be $C^p$.
When one assembles all the restrictions above, we see that $p=2k+2m+1\ge5m-1$ and therefore conclude that $m\ge 2\left\lfloor\frac{d}{4}\right\rfloor+2$.
In particular, this means that $p\ge 10\left\lfloor\frac{d}{4}\right\rfloor+9$, which explains the definition of $r_0(d)$.
\end{remark}


\subsubsection{Metric configuration on the model Euclidean space}


Now let us define local metric configurations in a model Euclidean space.
Fix $V=\Rbb^d$ with the standard Euclidean inner product on it. Let $B_r$ be the open ball of radius $r$ centered at $0$ and set 
\begin{equation}\label{eqn:Zdefn} Z
=\left\{(\psi,s)\in C^{0}(\bar B_4,\Rbb)\times C^{0}(\bar B_4,\textrm{Sym}^{2}V^{*})\;\middle|\;
\psi(x)=0,s_x=0 \text{ for all } x\in\partial \bar B_4 \right\}.\end{equation}
For all $(\psi,s)\in Z$, $\psi$ and $s$ can be extended to all of $V$ by $0$ continuously.
We define the norm $\|\cdot\|_Z$ on $Z$ via the formula
\[\|(\psi,s)\|_Z=\|\psi\|_\infty+\sup_{x\in \bar B_4} \|s_x\|_{\mathrm{op}},\]
where $\|s_x\|_{\mathrm{op}}$ is the operator norm with respect to the standard Euclidean norm on $V$ which we denote by $s^{\mathrm{Euc}}$ throughout.
We set
\[\Ccal^p=\left\{ f\in \Diff^{p}(V) \mid  f=id \text{ on } V\setminus B_3\right\},\]
which we equip with the $C^p$ topology.
By restriction, the conditions allow us to also consider any $f\in \Ccal^p$ as a diffeomorphism on $\bar B_4$, which we denote by the same letter.

If $\Gcal=\Diff^{2k}(\bar B_4)$, then $\Gcal$ naturally acts on $Z$ by the usual action on each factor.
More explicitly
\[(f\cdot (\psi,s))_y=\left(\psi(f^{-1}(y)), (v,w)\mapsto s_{f^{-1}(y)}(D_yf^{-1}v,D_yf^{-1}w)\right)\]
for $f\in \Gcal$ and $(\psi,s)\in Z$.
One similarly obtains a $\Ccal^p$-action on $Z$ in the same way, under our convention of restriction to $\bar B_4$.

With this in mind, we show that the model Euclidean space has the analogue of an AIRLM.

\begin{proposition}\label{ModelShaKha} There is a probability measure $\rho$ on $Z$ such that the following two conditions hold:
\begin{enumerate}
\item For $\rho$-almost every $c=(\psi,s)\in Z$, we have $0\leq\psi\leq1$ and $\psi(0)>0$, and there exists a compact subset $K_c\subset B_1$ outside of which both $\psi$ and $s$ vanish. 
Moreover, for every $x\in\bar B_4$, $s_x$ is positive semidefinite and is positive definite if and only if $\psi(x)>0$.
     \item $\Hcal(f_*\rho,\rho)\to 0$ as $f\to id$ in $\Ccal^p$.
\end{enumerate}
    
\end{proposition}
    

\begin{proof}
Let $\Lambda$ be the probability measure on $\Gcal$ from \cref{thm:Kha} applied to $\Omega=B_4$.  
For every open ball $D$ with rational radius centered at a rational point for which $\bar D\subset B_4$, the set
\[A_D=\{h\in \Gcal\mid h^{-1}(0)\in D,~h(\bar D) \subset B_1\},\]
is open in $\Gcal$, and the sets $\{A_D\}$ form a countable open cover of $\Gcal$.
Therefore one can find some such $D$ such that $\Lambda(A_D)>0$.
Fix this choice for the remainder of the proof. 

Choose a smooth bump function $\psi_D$ on $D$ so that $0\le \psi_D\le 1$ with $\supp \psi_D=\bar D$ and $\psi_D(x)>0$ if and only if $x$ is in the interior. 
We define an element $c_D$ in $Z$ by
\[c_D=(\psi_D,\psi_D s^\mathrm{Euc}),\]
where
$$(\psi_D s^{\mathrm{Euc}})_x(v,w)=\psi_D(x) s^{\mathrm{Euc}}_x(v,w),$$ 
for $x\in \bar B_4$ and $v,w\in V$. 

Define $\Psi : \Gcal \to Z$ via $\Psi(h)= h_*c_D$.
It follows that
\[\Psi(h)_{y}=\left(\psi_D( h^{-1}(y)), (h_*(\psi_D s^{\mathrm{Euc}}))_y:(v,w)\mapsto \psi_D(h^{-1}(y))s^{\mathrm{Euc}}(D_yh^{-1}v,D_yh^{-1}w)\right),\]
for each $h\in \Gcal$.

The map $\Psi$ is continuous since convergence in $\Gcal$ implies uniform convergence of first derivatives and their inverses.
If $\sigma=\Psi_*\Lambda$, then the confluence of $L_f$-quasi-invariance of $\Lambda$ for $f\in \Ccal^{p}$ and the chain rule gives that $\Psi(f\circ h)=f_*\Psi(h)$ for $f\in \Ccal^p$ and $h\in \Gcal$.
In particular, $f_*\sigma=\Psi_*((L_f)_*\Lambda)$ is equivalent to $\sigma=\Psi_*\Lambda$.

Define the measurable set
\[ A=\{(\psi,s)\in Z\mid\psi(0)>0,~\supp(\psi,s)\subset B_1\}.\] 
As $D_yh^{-1}$ is invertible, $\psi_D( h^{-1}(y))>0$ if and only if $y\in h(D)$ and $h_*(\psi_D s^{\mathrm{Euc}})$ is positive definite on $h(D)$.
Furthermore $(h_*(\psi_Ds^{\mathrm{Euc}}))_y=0$ for all $y\notin h(D)$, which implies that
\[\supp\Psi(h)=h(\bar D).\]
Consequently $\Psi^{-1}(A)=A_D$ and $\sigma(A)=\Lambda(A_D)>0$. 

Define the normalized probability measure $\rho=\sigma\restrict{A}$ on $Z$ via
\[\rho(C)=\frac{\sigma(C\cap A)}{\sigma(A)},\]
for any measurable set $C\subseteq Z$. 
By construction, $\rho$ satisfies all the conditions in item (1).

The remainder of the proof is devoted to showing item (2).
First, note that the group $\Ccal^p$, equipped with the $C^p$-topology, is completely metrizable.
Additionally, $Z$ is separable as it is a subspace of a product of spaces of continuous functions with finite-dimensional target spaces. Therefore, $L^2(Z,\sigma)$ is separable.

For $f\in \Ccal^p$, we define
\[P_f = f_*\rho,\qquad\zeta_f=\sqrt{\frac{dP_f}{d\sigma}},\]
where the former is a probability measure on $Z$ and the latter is in $ L^{2}(Z,\sigma)$. Since $\rho\ll \sigma$ and $f_*\sigma\sim\sigma$
\[\Hcal(P_f,P_g)=\left\|\zeta_f-\zeta_g\right\|_{L^{2}(Z,\sigma)},\] for all $f,g\in \Ccal^p$. 
Here, quasi-invariance of $\sigma$ allows us to measure this distance in the same fixed Hilbert space.
For every $\delta>0$, we will show that there is an open neighborhood of the identity in $\Ccal^p$ such that $\Hcal(P_f,\rho)\le 2\delta$ for all $f$ in that open neighborhood.

Fix $\delta>0$.
By separability of $L^2(Z,\sigma)$, there exists a countable subset $\{\zeta_{f_j}\}_{j\in\Nbb}$ which is dense in $\{\zeta_f\mid f\in\Ccal^p\}$.
Consequently, the sets
\[
C_j=\{f\in\Ccal^p\mid\Hcal(P_f,P_{f_j})\leq\delta\},
\]
form a countable cover of $\Ccal^p$.
Moreover, each such set is closed in $\Ccal^p$.
Indeed, since the action of $\Ccal^p$ on $Z$ is continuous, the map
$f\mapsto P_f$ is continuous with respect to the weak topology, and therefore by Property (4) in \cref{backH}, the map $f\mapsto\Hcal(P_f,P_{f_j})$ is lower semicontinuous.
As $C_j$ is a sublevel set of this function, it is closed.

To finish, note that $\Ccal^p$ is covered by closed sets so the Baire category theorem shows that there is a $j_0$ such that $C_{j_0}$ contains a nonempty open subset $O$ in $\Ccal^p$.
Let us fix $g\in O$, then $g^{-1}O$ is an open neighborhood of the identity in $\Ccal^p$. If $f\in g^{-1}O$ then $gf\in C_{j_0}$ and $g\in C_{j_0}$. Hence,
\[\Hcal(f_{*}\rho,\rho)=\Hcal(P_{gf},P_{g})\le \Hcal(P_{gf},P_{f_{j_0}})+\Hcal(P_{f_{j_0}},P_{g})\le 2 \delta,\]
and we conclude item (2).     \end{proof}

We now continue to the proof of \cref{ShaKhaabs}.
The idea is to use a frame $b$ and a scaling parameter $t\in\R_{>0}$ to transport $\rho$ to a measure $P_{b,t}$ on the space of local metric configurations on $M$.
The key fact we use is that as $t\to 0$, the change of coordinates associated to a diffeomorphism $f$ and the frames $b$, $f\cdot b$ approaches the identity in the $C^p$-topology.
This convergence is uniform over compact sets, which will allow us to compare the pushforwards $f_*P_{b,t}$, $P_{f\cdot b,t}$ via \cref{ModelShaKha}.
Averaging over the frame bundle with respect to the invariant measure $\what\nu$ will then yield the desired AIRLM.


\begin{proof}[Proof of \cref{ShaKhaabs}]

Let us consider $Q$ as a compact subset in $\Diff^{p}(M)$ via $\alpha$. It is enough to find a sequence of Borel probability measures $\{\nu_t\}_{t^{-1}\in \N}$ on $\Xsc_{TM}$ such that
\begin{enumerate}
    \item for each $t$, $\nu_t({TM}_F)=1$,
    \item for each $t$, $\displaystyle\lim_{\gamma\to e}\mathcal H(\alpha(\gamma)_*\nu_t,\nu_t)=0$, and
    \item $\displaystyle\lim_{t\to 0}\sup_{f\in Q} \Hcal (f_*\nu_t,\nu_t)=0$.
\end{enumerate}
Note that the continuity of $\alpha$ allows us to translate items (1)--(3) into an AIRLM.

We transport $\rho$ from the model Euclidean space in \cref{ModelShaKha} to $M$ by fixing a frame $b:V\to T_xM$ at $x$ and defining $f\cdot b$ at $f(x)$ for all $f\in \Diff^{p}(M)$ by $f \cdot b_x :V\to T_{f(x)}M$, where $f\cdot b_x=D_xf\circ b_x$.

Fix a smooth Riemannian metric $g^0$ on $M$ and also $0<\iota<\text{inj}(M)$, where $\text{inj}(M)$ is the injectivity radius of $M$.
Such an $\iota$ exists by compactness of $M$.
Given a frame $b=(x,b_x)\in\Fr(TM)$, define the chart
$k_b:V\to U_x$ at $x$ by the formula 
\[ k_{b}(v)=\exp_{x}\left(\frac{b_x(v)}{\sqrt{1+\iota^{-2}g_x^0(b_x(v),b_x(v))}}\right),\] where \[U_x =\exp_x \left(\{v\in T_xM \mid g_x^0(v,v) < \iota^2\}\right),\] and $\exp_x:T_xM\to M$ is the exponential map with respect to $g^0$. One can directly check that \[k_{b}(0)=x, \qquad D_{0}k_{b} =b_x.\]
Define the rescaled chart map $I_{b, t}$ at $x$ as
\[ I_{b,t} : V \to U_x, \qquad I_{b,t}(z)=k_{b}(tz).\]
For $c=(\psi,s)\in Z$, extend both entries by zero to obtain a map on all of $V$.
Let us define the map 
\begin{align*}
T_{b,t} : Z&\to C^{0}(M,\Rbb)\times C^{0}(M,\textrm{Sym}^{2}T^*M),\\
c&\mapsto (\phi,q)
\end{align*}
where $(\phi,q)$ is the pair on $M$ obtained by transporting $c$ by $I_{b,t}$ and extending by zero off of $U_x$. Explicitly, for $y=I_{b,t}(z)$ and $v,w\in T_yM$, set \[ \phi(y)=\psi(z),\qquad q_y(v,w)=s_z(D_yI_{b,t}^{-1}v,D_yI_{b,t}^{-1}w). \]
Let us also define \[P_{b,t}=(T_{b,t})_*\rho\] where $\rho$ is the probability measure we constructed in \cref{ModelShaKha}.
Finally, for each $t\in\R_{>0}$, define
\[\nu_t= \int_{\Fr(TM)} P_{b,t} d\what{\nu}(b),\]
where $\what\nu$ is the $\Gamma$-invariant measure on $\Fr(TM)$.
One can consider $\nu_t$ as the pushforward of $\what\nu\otimes\rho$ with respect to the map
\begin{align*}\Fr(TM)\times Z&\to C^{0}(M,\Rbb)\times C^{0}(M,\textrm{Sym}^{2}T^*M),\\
(b,c)&\mapsto T_{b,t}(c)
\end{align*}
which is continuous since the charts and their inverse
differentials vary continuously with the frame $b$.
The desired sequence of measures will then be $\{\nu_t\}_{t^{-1}\in\N}$.

First, note that $\nu_t (TM_F)=1$ for each $t$.
Indeed, by item \textup{(1)} of \cref{ModelShaKha}, invertibility of $D_zI_{b,t}$ preserves positive semidefiniteness and the equivalence between $\phi(y)>0$ and positive definiteness of $q_y$.
Moreover, for every frame $b=(x,b_x)$ based at $x\in F$,
we have $\phi(x)=\psi(0)>0$ for $\rho$-almost every configuration.
Consequently $\nu_t$ is a probability on $\Xsc_{TM}$ and $\nu_t(TM_F)=1$ for every $t>0$.


For $f\in \Diff^{p}(M)$ and $b=(x,b_x)\in \Fr(TM)$, $f \cdot b=(f(x),D_xf\circ b_x)$ is a frame at $f(x)$ and hence $P_{f \cdot b,t}$ is well-defined. 
For the remaining two items, it is enough to show the following claim.


\begin{claim}\label{claim:KQ}
Let $K\subseteq\Fr(TM)\restrict{F}$ and
$Q\subset\Diff^p(M)$ be nonempty compact sets.
Then
\[ \lim_{t\to 0^+}\ \sup_{b\in K,\,f\in Q} \Hcal(f_*P_{b,t},P_{f \cdot b,t})=0.\]
For each fixed $0<t\le1$, we also have
\[ \lim_{f\to \id_M}\ \sup_{b\in K}\Hcal(f_*P_{b,t},P_{f \cdot b,t})=0.\] 
\end{claim}


Assuming \cref{claim:KQ} momentarily, let us prove items \textup{(2)} and \textup{(3)}. Fix $0<\theta<1$ and choose a compact $K\subset\Fr(TM)\restrict{F}$ with $\what\nu(K)>1-\theta$. 
For $f=\alpha(\gamma)$, invariance of $\what\nu$ gives
\[ f_*\nu_t=\int f_*P_{b,t}\,d\what\nu(b),\qquad\nu_t=\int P_{f \cdot b,t}\,d\what\nu(b).\]
Note that 
\[
 \Hcal^2(f_*\nu_t,\nu_t) \le \int\Hcal^2(f_*P_{b,t},P_{f \cdot b,t})\,d\what\nu(b) \le \sup_{b\in K}\Hcal^2(f_*P_{b,t},P_{f \cdot b,t})+2\theta.
\]
This gives the desired inequalities since for each $t$, $$\lim_{\gamma\to e}\mathcal H(\alpha(\gamma)_*\nu_t,\nu_t)=0,$$ and
     \[\lim_{t\to 0}\sup_{f\in Q} \Hcal (f_*\nu_t,\nu_t)=0.\]


Finally, let us prove \cref{claim:KQ}.
We first compare the probabilities along convergent sequences of frames and diffeomorphisms. Let $b_j\to b$, with base points $x_j\to x$, and let $f_j\to f$ in $\Diff^p(M)$. 
In the remainder of the proof, we consider the two cases where either 
\begin{enumerate}[label=\alph*)]
\item $t_j\to 0$, or 
\item $t_j=t>0$ and $f_j\to f=\id_M$.
\end{enumerate}

Write 
$f_jb_j= f_j  \cdot b_j=D_{x_j}f_j\circ b_j$ for the transported frame. The change of coordinates is therefore
\[ B_j=k_{f_j  b_j}^{-1}\circ f_j\circ k_{b_j}: \Omega_j\longrightarrow V,\qquad \Omega_j=(f_j\circ k_{b_j})^{-1}(U_{f_j(x_j)})\subseteq V. \]
The open set $\Omega_j$ contains $0$, and the chain rule gives \[ B_j(0)=0,\qquad D_0B_j=(f_j  b_j)^{-1}\circ D_{x_j}f_j\circ b_j=\id_V.\]
Choose $R>0$ such that $f(k_b(\bar B_R))\subset U_{f(x)}$, which is given in each of our two cases by the following:
\begin{enumerate}[label=\alph*)]
\item If $t_j\to0$, this domain is open and contains $0$, since $k_b(0)=x$ and $f(x)\in U_{f(x)}$. Thus it contains some closed ball $\overline B_R$ with $R>0$. Any such $R$ will suffice, since eventually $3t_j<R$.
\item If $t_j=t>0$ and $f=\id_M$, the domain is all of $V$ since $k_b(V)=U_x$. Thus every finite $R>0$ works and hence we choose $R>3t$.  
\end{enumerate}
In particular, these choices give
$$\max_{y\in \bar B_R} d_M(f(k_b(y)),f(x))<\iota.$$ Uniform convergence of $f_j\circ k_{b_j}$ on $\bar B_R$ and convergence of $f_j(x_j)$ to $f(x)$ then give
\[ f_j(k_{b_j}(\bar B_R))\subset U_{f_j(x_j)}\] for all sufficiently large $j$ and therefore $\bar B_R\subset\Omega_j$.
The maps $k_{b'}$ depend smoothly on the frame $b'$. Since $f_j\to f$ in $C^p$ and $f_jb_j\to fb$, the chain rule gives \[ B_j\rightarrow B=k_{fb}^{-1}\circ f\circ k_b, \] in $C^p(\bar B_R, V)$.

In either case above, for all sufficiently large $j$ we have $3t_j<R$. Hence the rescaled map
\begin{align*}
A_j:t_j^{-1}\Omega_j&\rightarrow V,\\
v&\mapsto t_j^{-1}B_j(t_jv)
\end{align*}
is defined on $\overline B_3$. 
Indeed, fix a large $j$ for which $\bar B_R\subset \Omega_j$ and $3t_j<R$. If $v\in \bar B_3$ then $|t_j v|=t_j|v|\le 3t_j<R$ hence, $t_jv \in B_R \subset \Omega_j$. 
We claim that $A_j\to\id_V$ in $C^p(\bar B_3,V)$ in each of the two cases. 
\begin{enumerate}[label=\alph*)]
\item If $t_j\to0$, then $D_zA_j=D_{t_jz}B_j$ converges uniformly to $\id_V$ by $C^1$-convergence of $B_j$ and $D_0B=\id_V$. Since $A_j(0)=0$, the fundamental theorem of calculus gives
\[ \sup_{v\in\bar B_3}|A_j(v)-v| \le 3\sup_{v\in \bar B_3}\|D_vA_j-\id_V\|.\] 
Indeed, for $v\in \bar B_3$, let 
\begin{align*}
c_v:[0,1]&\to V,\\
s&\mapsto A_j(sv)-sv.
\end{align*}
Then $c_v$ is well-defined on $[0,1]$ since $|sv|\le |v|\le 3$.
As $A_j(0)=0$, we have $c_v(0)=0$ and $c_v(1)=A_j(v)-v$, and hence the fundamental theorem of calculus gives
\[ A_j(v)-v=c_v(1)-c_v(0)=\int_0^1(D_{sv}A_j (v)-v)\,ds.\]
Consequently
\[|A_j(v)-v|\le |v|\int_0^1\|(D_{sv}A_j-\id_V)\| ds \le |v|\sup_{w\in\bar B_3}\|D_wA_j-\id_V\|\le 3\sup_{w\in\bar B_3}\|D_wA_j-\id_V\|.\]
This shows that $A_j\to \id_V$ uniformly in $C^1$.  For $2\leq\ell\leq p$, the derivatives $D^\ell_v A_j=t_j^{\ell-1}D^\ell_{t_jv} B_j$ tend uniformly to zero by the common $C^p$ bound for $B_j$.

Indeed, recall that $B_j\to B$ in $C^p(\bar B_R, V)$. Hence, for all sufficiently large $j$, there is a constant $C$ independent of $j$ such that $\|D^\ell_w B_j \|\le C$ for all $w\in \bar B_R$. For every $v\in \bar B_3$, we have $t_j v\in \bar B_R$ for all sufficiently large $j$. Therefore, 
\[\sup_{v\in\bar B_3}\|D_v^\ell A_j\| \leq C t_j^{\ell-1}\to 0.\]
\item If $t_j=t>0$ and $f=\id_M$, then $B=\id_V$ and rescaling by the fixed number $t$ gives the same $C^p$-convergence directly.
\end{enumerate}

To apply \cref{ModelShaKha}, fix a smooth bump function $\chi:V\to[0,1]$ supported in $B_3$ and equal to $1$ near $\bar B_1$.  For $ v\in B_3$, set \[a_j(v)=v+\chi(v)(A_j(v)-v),\] and extend it by the identity to all of $V$.
Then, as $\chi$ is fixed,$A_j\to \id_V$ and hence $a_j-\id_V\to0$ in $C^p$. For all sufficiently large $j$, $\|D(a_j-\id_V)\|_\infty<1$, so the
equation $a_j(v)=w$ has a unique solution by contraction. The inverse function theorem gives a $C^p$ inverse and continuity of inversion on $\overline B_4$ gives $a_j\to\id_V$ in $\Ccal^p$.

For $v$ in the domain of $A_j$, one computes
\begin{align*}
I_{f_jb_j,t_j}(A_j(v)),
&=k_{f_jb_j}(t_jA_j(v)),\\
&=k_{f_jb_j}(B_j(t_jv)),\\
&=f_j(k_{b_j}(t_jv)) =f_j(I_{b_j,t_j}(v)).
\end{align*}
As $a_j=A_j$ on a neighborhood of $\bar B_1$, $f_j\circ I_{b_j,t_j}$ and $I_{f_jb_j,t_j}\circ a_j$ are the same on that open neighborhood.

Since $\rho$-almost every configuration is supported in $B_1$, one can check from the definition that \[ f_j\cdot T_{b_j,t_j}c=T_{f_jb_j,t_j}(a_j\cdot c),\] for $\rho$-almost every $c\in Z$.
Indeed, fix $c=(\psi,s)\in Z$ with support $K_c\subset B_1$. Define the functions
\[ F_1=f_j\circ I_{b_j,t_j}:V\to M,\qquad F_2=I_{f_jb_j,t_j}\circ a_j:V\to M. \]
Then the chain rule identifies $f_j\cdot T_{b_j,t_j}c$ with the transport of $c$ by $F_1$, and $T_{f_jb_j,t_j}(a_j\cdot c)$ with its transport by $F_2$.

Since $a_j=A_j$ near $\bar B_1$ and $f_j\circ I_{b_j,t_j}=I_{f_jb_j,t_j}\circ A_j$ as well, $F_1=F_2$ on an open neighborhood of $K_c$. For $y=F_1(v)=F_2(v)$ with $v\in K_c$, both transports have scalar entry $\psi(v)$. Their bilinear form entries, evaluated at
$u,w\in T_yM$, are given by
\[ s_v\left((D_vF_1)^{-1}u,(D_vF_1)^{-1}w\right),\qquad  s_v\left((D_vF_2)^{-1}u,(D_vF_2)^{-1}w\right), \]
respectively.
These agree since $D_vF_1=D_vF_2$ and both vanish outside $F_1(K_c)=F_2(K_c)$. Since the support condition holds for $\rho$-almost every $c\in Z$, we have
\[ f_j\cdot T_{b_j,t_j}c=T_{f_jb_j,t_j}(a_j\cdot c),\] for $\rho$ almost every $c\in Z$ 

Now, let us consider two measures in the limit.
For any measurable set $A$, the preceding identity gives
 \begin{align*}
 \left((f_j)_*P_{b_j,t_j}\right)(A)
 &=\rho\left(\{c\in Z\mid f_j\cdot T_{b_j,t_j}c\in A\}\right),\\
 &=\rho\left(\{c\in Z\mid T_{f_jb_j,t_j}(a_j\cdot c)\in A\}\right),\\
 &=\left((a_j)_*\rho\right)(T_{f_jb_j,t_j}^{-1}(A)).
 \end{align*}
Consequently,
\[ (f_j)_*P_{b_j,t_j}=(T_{f_jb_j,t_j})_*((a_j)_*\rho),\qquad P_{f_jb_j,t_j}=(T_{f_jb_j,t_j})_*\rho, \]
where the second equality is the definition of $P_{f_jb_j,t_j}$.

Finally, we are ready to apply \cref{ModelShaKha}. By contraction of Kakutani--Hellinger distance under pushforward and \cref{ModelShaKha}, we see that
\begin{equation}\label{Hmodcont} \Hcal((f_j)_*P_{b_j,t_j},P_{f_jb_j,t_j})\le \Hcal((a_j)_*\rho,\rho)\to 0\end{equation} as $j\to \infty$ in each of the two cases.

\begin{enumerate}[label=(\roman*)]
\item  If the first limit failed, there would be $\varepsilon>0$ and sequences $t_j\to0$, $b_j\in K$, and $f_j\in Q$ such that
\[ \Hcal((f_j)_*P_{b_j,t_j},P_{f_jb_j,t_j})\ge\varepsilon,\] for every $j$.
By compactness of $K$ and $Q$, pass to a convergent subsequence along which $b_j\to b\in K$ and $f_j\to f\in Q$. Since $t_j\to0$, Equation \eqref{Hmodcont} applies to this subsequence and gives a contradiction.
\item Fix $0<t\leq1$. If the second limit failed, there would be $\varepsilon>0$ and sequences $f_j\to\id_M$ in $\Diff^p(M)$ and $b_j\in K$ such that
\[ \Hcal((f_j)_*P_{b_j,t},P_{f_jb_j,t})\ge\varepsilon,\] for every $j$.
By compactness of $K$, pass to a subsequence along which $b_j\to b\in K$. Here the convergence $f_j\to\id_M$ is given and $t_j=t$ remain fixed. Equation \eqref{Hmodcont} applies to this subsequence with $t_j=t$ and $f=\id_M$ and hence gives a contradiction.
\end{enumerate}
This proves both limits and completes the proof.
\end{proof}


\subsection{Extending the continuous invariant metric to \texorpdfstring{$M$}{M}}\label{sec:extensiontoM}
From \cref{sec:verifyingshaka}, we have found a continuous $\Gamma$-invariant metric on a nonempty, open subset of $M$.
In this subsection, we show that there is a continuous metric on all of $M$.
We mention that this argument holds for any invariant Borel measure $\mu$.
Indeed, even if we only assume that $\mu$ is the Dirac measure on a single point, that is, $\Gamma$ has a global fixed point, then we can still conclude the statement under measurable compact reduction.
One should juxtapose this with Thurston stability, where one has to assume a global fixed point as well as a trivial differential at that point.



As we saw in Section \ref{sec:AIRLMexistence}, the existence of an invariant probability $\lambda$ on the space of local metric configurations gives a continuous invariant metric on an open subset on $M$.
Here we will argue that if one considers not just a single probability $\lambda$ but all such invariant measures, then one can conclude that an invariant metric is defined on all of $M$.

To this end, let
\[\Lcal=\left\{  F\subseteq M  \;\middle|\;
  \begin{array}{@{}l@{}}
    F\text{ is nonempty, closed, and }\Gamma\text{-invariant},\\
    \Fr(TM)\restrict{F}\text{ carries a }\Gamma\text{-invariant Borel probability}
  \end{array}\right\}.\]
Note that \cref{prop:spectralgap,ShaKha} show that for all $F\in\Lcal$, there is a $\Gamma$-invariant probability measure $\lambda_F$ on $\Xsc_{TM}$ such that $\lambda_F(TM_F)=1$. Furthermore, \cref{prop:openinvm} says that there exists an open set $U_{\lambda_F}$ for which there is a continuous invariant metric on $U_{\lambda_F}$. 
Denote the union of all such sets by
\[U=\bigcup_{F\in \Lcal}U_{\lambda_F}.\] Recall that $U$ is nonempty as we saw in the previous section.
We can put a continuous $\Gamma$-invariant metric on all of $U$ thanks to the following observation.


\begin{lemma}\label{singlemsr}
There is a single $\Gamma$-invariant Borel probability $\lambda'$ on $\Xsc_{TM}$ with $\lambda'(TM_{\bar{U}})=1$ and $U_{\lambda'}=U$.
\end{lemma}

\begin{proof}
As the $U_\lambda$ form an open cover of $U$, we can choose a countably infinite subcover \[U=\bigcup_{j\in\N}U_{\lambda_j}.\]
Define a new probability measure $\lambda'$ as $\lambda'(A)=\sum_{j\ge1}2^{-j}\lambda_j(A)$ for every Borel subset $A\subseteq\Xsc_{TM}$. This is a $\Gamma$-invariant probability as each $\lambda_j$ is invariant. 
We also define
\[\Phi_{\lambda'}(x)=\sum_{j\geq1}2^{-j}\Phi_{\lambda_j}(x)=\int_{\Xsc_{TM}}\phi d\lambda'(\phi,q).\]
All summands are nonnegative and all weights are positive, hence $\Phi_{\lambda'}(x)>0$ exactly when $\Phi_{\lambda_j}(x)>0$ for some $j$. Consequently $U_{\lambda'}=U$ by definition and hence there is a continuous $\Gamma$-invariant metric on $U$ (see the statement of \cref{prop:openinvm}). 
\end{proof}

The main goal of this section is to show that this metric exists on all of $M$ by showing the following.


\begin{theorem}\label{thm:wholeM}
The open set $U$ coincides with $M$.
\end{theorem}


We do this in two stages.
First, we show that if the boundary of $U$ is nontrivial, then we may extend the corresponding invariant measure to the full flag bundle over the boundary.
Then, by \cref{abstractlift}, the amenability of the group of upper triangular matrices shows that we can lift this measure to the frame bundle $\Fr(TM)$.


\begin{proof}[Proof of \cref{thm:wholeM}]
Let $D=\partial U$ be the boundary of $U$. Note that $D$ is closed and $\Gamma$-invariant. 
We want to show that $D=\emptyset$, so assume for contradiction that it is not.


\begin{claim}\label{Fcalmsr}
    $\Fcal(TM)\restrict{D}$ admits a $\Gamma$-invariant probability measure $\eta$. 
\end{claim}


Assuming \cref{Fcalmsr} momentarily, let us indicate how to finish the proof, and we will return to the proof of the claim afterwards.
Since $\Fcal(TM)\restrict{D}$ can be identified with $\Fcal(TM)\restrict{D}=\Fr(TM)\restrict{D}/P$, where $P$ is the group of upper triangular matrices, \cref{abstractlift} shows that there is also a $\Gamma$-invariant measure $\what\nu$ on $\Fr(TM)\restrict{D}$. Therefore $D\in \Lcal$ and the previously chosen measure $\lambda_D$ defines the open set $U_{\lambda_D}$ by \cref{prop:openinvm}.

By definition, $U_{\lambda_D}\subseteq U$, however since $\lambda_D(TM_D)=1$, continuity of $\phi$ and a countable dense subset of $D$ imply that $\Phi_{\lambda_D}(x)>0$ for some $x\in D$.
Hence $U_{\lambda_D}\cap D\neq\emptyset$, which shows that
$$\emptyset\neq U_{\lambda_D}\cap D\subseteq U\cap D=U\cap \partial U,$$
contradicting that $U$ is open.
Therefore $D=\emptyset$ and $U=M$, as $M$ is connected.


It remains to prove \cref{Fcalmsr}. Fix $\lambda'$ as in \cref{singlemsr}. For $j\in\Nbb$, choose $x_j\in U$ tending to a point of $D$ and set
\[ t_j=\Phi_{\lambda'}(x_j),\qquad O_j=\{x\in M\mid t_j/2<\Phi_{\lambda'}(x)<2t_j\}.\]
Then $t_j>0$ and $t_j\to0$ as $j\to \infty$.
Moreover, each $O_j$ is $\Gamma$-invariant, contains $x_j$, and has compact closure in $U$. 

Let $\pi_{\text{Flag}}:\Fr(TM)\to\Fcal(TM)$ be the map which sends a frame to the complete flag spanned by its successive initial segments and write $\pi:\Fcal(TM)\to M$ for the base projection.
For $x\in U$, choose an $h_x$-orthonormal frame $b_x : V\to T_xM$ and define the probability $\Delta_x=(O_x)_{*}\text{Haar}_{O(V)}$ on $\Fcal(T_xM)$ by pushing forward the normalized Haar measure 
on $\mathrm{O}(V)\cong \mathrm{O}(d)$ under the following measurable map
\begin{align*}
O_x: \mathrm{O}(V)&\to\Fcal(T_xM).\\
k&\mapsto \pi_{\text{Flag}}(b_x\circ k)
\end{align*}
Haar invariance makes $\Delta_x$ independent of the choice of $b_x$.

The metric $h$ defines a $\Gamma$-invariant Riemannian density $d\vol_h$ on $U$.  Let
\[dm_j=\frac{d\vol_h\restrict{O_j}}{\vol_h(O_j)},\]
be the normalized probability measure of $d\vol_h$ on $O_j$.
Since $D_x\alpha(\gamma)$ sends $h_x$-orthonormal frames to $h_{\gamma x}$-orthonormal frames, it sends $\Delta_x$ to $\Delta_{\gamma x}$.
 Consequently,  the Borel probability 
\[\eta_j= \int_{O_j}\Delta_x\,dm_j(x),\]
on $\Fcal(TM)$ is $\Gamma$-invariant and $\pi_*\eta_j=m_j$.
As $\Fcal(TM)$ is compact and metrizable, a subsequence of the $\eta_j$ weak-$*$ converges to a probability measure $\eta$.
Each $\gamma\in\Gamma$ acts continuously on flags, therefore we obtain $\gamma_*\eta=\eta$ in the limit.

Finally, the closed set $\pi^{-1}(\overline U)$ has full measure for every $\eta_j$, and hence also for $\eta$.
Furthermore
\[ 0\le \int_{\Fcal(TM)}\Phi_{\lambda'}\circ\pi d\eta =\lim_{j\to\infty}\int_M \Phi_{\lambda'} dm_j   \leq\lim_{j\to\infty}2t_j=0 .\]
As $\Phi_{\lambda'}\ge0$ and $U=\{\Phi_{\lambda'}>0\}$, it follows that $\eta(\pi^{-1}(U))=0$. Thus $\eta$ gives full measure to $\pi^{-1}(\overline U\setminus U)=\Fcal(TM)\restrict{D}$. This shows \cref{Fcalmsr} and hence completes the proof. \end{proof}



\section{The proof of Theorems \ref{thm:maintool}--\ref{thm:mainpadic}}

In this section we prove the main theorems of the paper.
In order to do this, we will need to smooth continuous invariant metrics in order to upgrade their regularity, which is the purpose of \cref{sec:smoothing}.
After this, we will finish the proofs of the theorems from the introduction in \cref{sec:consequences}.


\subsection{Smoothing continuous invariant metrics}\label{sec:smoothing}
Once one finds a continuous $\Gamma$-invariant metric on $M$, it is well known that one can find a smooth invariant metric using Property (T).


\begin{proposition}\label{smoothingprop}
Let $\Gamma$ be a second countable Hausdorff group with Property (T) and $\alpha:\Gamma\to \Diff^{r}(M)$ be a continuous homomorphism, where $r\in\N\cup\{\infty\}$ and $r\ge 2$.
If there exists a continuous $\Gamma$-invariant Riemannian metric $h$ on $M$, then there exists a $\Gamma$-invariant, $C^{r-1-\delta}$-metric on $M$ for all $0<\delta<1$.
\end{proposition}


The existence of a continuous metric allows us to work in the Hilbert space $$\Hsc=L^2(M,\textrm{Sym}^{2}T^*M;h,d\vol_h).$$
We adapt the Hilbert space averaging argument of Fisher and Margulis \cite[\S3.1]{FisherMargulis2005} by taking midpoints using a Kazhdan pair. This gives exponential convergence in the Hilbert norm for the general topological groups considered herein. Combining this with the composition estimate of \cite[Lem 6.4]{FisherMargulis2005} and the H\"older interpolation estimate of \cite[Lem 6.3]{FisherMargulis2005}, we conclude \cref{smoothingprop}.

Fix a smooth background metric $g_0$ on $M$. For a $C^k$-diffeomorphism $F:M\to M$, write $J_k(F)$ for the supremum of the operator norms of the linear maps
\begin{align*}J^k_{F(x)}(M,\Rbb)&\rightarrow J^k_x(M,\Rbb),\\ 
j^k_{F(x)}u&\mapsto j^k_x(u\circ F)
\end{align*}
where $x\in M$.
Let us recall the following two lemmas of Fisher and Margulis.


\begin{lemma}[{\cite[Lem 6.4]{FisherMargulis2005}}]\label{lem64FM}
Fix $k\ge1$. For $F_1,\dots,F_n\in\Diff^k(M)$, put $N_k=\max_{1\leq i\leq n}J_k(F_i)$ and $N_1=\max_{1\leq i\leq n}J_1(F_i)$.
Then there is a polynomial $Q_k$, independent of $n$ and the
$F_i$, such that
\[ J_k(F_1\circ\cdots\circ F_n) \leq N_1^{kn}Q_k(nN_k).
\]
\end{lemma}


\begin{lemma}[{\cite[Lem 6.3]{FisherMargulis2005}} and the surrounding discussion]\label{lem63FM}
Let $E\to M$ be a smooth tensor bundle and let $m$ be a natural number. For $0<s<m$ with $s$ non-integral, there is $C_{m,s}<\infty$ such that every $u\in C^m(M,E)$ satisfies
\[ \|u\|_{C^s}\le C_{m,s}\|u\|_{C^0}^{1-s/m}\|u\|_{C^m}^{s/m}. \]
\end{lemma}


\begin{proof}[Proof of \cref{smoothingprop}]
Retain the smooth background metric $g_0$ on $M$ from above and for $\gamma\in\Gamma$, write $F_\gamma=\alpha(\gamma):M\to M$.

Let $h$ be the $\Gamma$-invariant continuous metric as in the hypotheses, let $E=\textrm{Sym}^2T^*M$, and let 
\[\Hsc=L^2(M,E;h,d\vol_h),\quad \|u\|_{\Hsc}^2 =\int_M |u_x|_{h,x}^2\,d\operatorname{vol}_h(x)<\infty.\] Here the inner product on $E$ is induced by $h$ and $d\vol_h$ is the continuous positive Riemannian density. 
Let $\pi(\gamma):\Hsc\to\Hsc$ be the operator given by  $\pi(\gamma)u=(F_{\gamma^{-1}})^*u$. Then for almost every $x\in M$ and all $v,w\in T_xM$,
\[ (\pi(\gamma)s)_x(v,w) = s_{F_{\gamma^{-1}}(x)} \left(D_xF_{\gamma^{-1}}v, D_xF_{\gamma^{-1}}w\right).\]
Each $F_\gamma$ preserves $d\vol_h$ and $\pi$ is a strongly continuous unitary representation. We may work in the real Hilbert space, as the Kazhdan inequality applies to it by complexification.

Fix a compact Kazhdan pair $(Q,\varepsilon)$ for $\Gamma$. Let $\Pi:\Hsc\to\Hsc^\Gamma$ be the orthogonal projection onto the closed subspace of invariant tensors. Then we construct a sequence of Riemannian metrics converging to $\Pi g_0$.


\begin{claim}\label{SM1}
We can choose a family of Riemannian metrics $\{g_j\}$, each of class $C^{r-1}$ when $r<\infty$ and is smooth when $r=\infty$,  and a number $0<\rho<1$ such that
\[ \|g_j-\Pi g_0\|_{\Hsc}\le \rho^j\|g_0-\Pi g_0\|_{\Hsc}. \]
Moreover, each $g_j$ is a convex combination of pullbacks $F^*g_0$, where $F$ is a composition of at most $j$ elements of $S=\alpha(Q^{-1})\cup\{\id_M\}$.
\end{claim}


\begin{proof}
Start with the chosen smooth metric $g_0$. Suppose that $g_j$ has been constructed and $\Pi g_j=\Pi g_0$. Set $v_j=g_j-\Pi g_0$. If $v_j=0$, take $g_{j+1}=g_j$. Otherwise $v_j$ belongs to $(\Hsc^\Gamma)^\perp$. The restriction of $\pi$ to this subspace has no non-zero invariant vector and therefore Property (T) gives
\[ \sup_{\gamma\in Q}\|\pi(\gamma)v_j-v_j\|_{\Hsc}\ge \varepsilon\|v_j\|_{\Hsc}.\]
Let $c=\min\{1,\varepsilon/2\}$ and choose $\gamma_j\in Q$ for which the displacement is at least $c\|v_j\|_{\Hsc}$, and set
\[ g_{j+1}=\frac{g_j+\pi(\gamma_j)g_j}{2}.\]
By definition of $\Pi$, we have $\Pi \pi(\gamma_j)=\Pi $ and in particular $\Pi g_{j+1}=\Pi g_0$.
Therefore
\[ \|g_{j+1}-\Pi g_0\|_{\Hsc}^2=\|v_j\|_{\Hsc}^2-\frac14\|\pi(\gamma_j)v_j-v_j\|_{\Hsc}^2\le (1-c^2/4)\|v_j\|_{\Hsc}^2.\]
The inductive construction also gives the assertion about convex combinations.
\end{proof}


\cref{SM1} only shows convergence in $\Hsc$, but we want convergence in $C^m$.
Therefore, we need to estimate the higher-order derivative norms. 
The argument below follows \cite{HKRH} and \cite[Cor 7.8]{BrownFisherHurtado2022}, which already use the corresponding calculations. 
In what follows, all $C^m$ norms are taken with respect to fixed smooth bundle norms.


\begin{claim}\label{SM2}
For every $m\in\N$ with $m+1\le r$ and every $\eta>0$, there is a constant $C_{m,\eta}<\infty$ such that
\[ \|g_{j+1}-g_j\|_{C^m}\le C_{m,\eta}e^{\eta j}.\]
When $r=\infty$, this holds for every $m\in\N$.
\end{claim}


\begin{proof}
Since $M$ is compact, $h$ and $g_0$ are compatible. Therefore there is a single $L\ge1$ such that $J_1(F)\le L$ for every $F\in\alpha(\Gamma)$, independent of the number of factors in $F$. Furthermore, fix $k=m+1$ and $\varepsilon>0$. By \cref{lem64FM}, a composition $F$ of at most $j$ elements of $S=\alpha(Q^{-1})\cup\{\id_M\}$ satisfies
\[ J_k(F)\le C_{k,\varepsilon}e^{\varepsilon j}.\]
See, for instance, the calculation in \cite{HKRH} or \cite[Cor 7.8]{BrownFisherHurtado2022}.

In local coordinate charts, the coefficients of the pullback metric can be written as
\[ (F^*g_0)_{ab}=\sum_{i,l}(g_0)_{il}(F)\,\partial_aF^i\,\partial_bF^l.\]
For a composition, $F$, of at most $j$ elements of $S$ and the smooth background metric $g_0$, derivatives up to order $m$ of coefficients $(F^*g_0)_{ab}$ of $F^*g_0$ are therefore bounded by $C'(1+J_{m+1}(F))^{D'}$ for some $C'$, $D'$. Since $M$ is compact, we only need finitely many local coordinate charts to cover $M$. Consequently, there is a uniform upper bound on such a $C'$ and the degree $D'$. 
Choosing $\varepsilon$ small enough that the degree of this polynomial times $\varepsilon$ is less than $\eta$, it follows that $\|F^*g_0\|_{C^m}\le C_{m,\eta}e^{\eta j}$ for every composition of length at most $j$. Applying this to the defining convex combinations proves the claim.
\end{proof}


Now, we interpolate the regularity. The interpolation estimate in \cref{lem63FM} starts from $C^0$. We obtain the required $C^0$-estimate from the Hilbert norm by averaging on a small coordinate ball. 
\begin{claim}\label{SM3}
Let $d=\dim(M)$. For every integer $m\ge1$ and every non-integral $0<s<m$, there is a constant $C$ such that
\[ \|u\|_{C^s} \le C\|u\|_{\Hsc}^{\,\theta}\|u\|_{C^m}^{\,1-\theta}, \qquad \theta=\frac{2}{d+2}\left(1-\frac{s}{m}\right)>0, \]
for all $u\in C^m(M,E)$.
\end{claim}

\begin{proof}
We work on sufficiently small local coordinate charts. In each local coordinate chart, the fiber norms on $E$ and positive density $d\vol_h$ are all compatible with the Euclidean norm and Lebesgue density. By compactness, we can moreover cover the whole manifold by finitely many such charts. 

Using coordinate balls that cover $M$, we obtain a fixed $t_0>0$ such that
\[ \|u\|_{C^0}\le C\bigl(t^{-d/2}\|u\|_{\Hsc}+t\|u\|_{C^1}\bigr), \]
for all $0<t\le t_0$.
For a local coefficient $w$ of $u$, fix $a,b$ and set \[w(p)= u_p\!\left(\left.\frac{\partial}{\partial x^a}\right|_p,\left.\frac{\partial}{\partial x^b}\right|_p\right),\] for $p\in M$. The mean-value theorem gives $|w(x)|\le |w(y)|+Ct\|u\|_{C^1}$ over the coordinate ball $B_t(x)$, while the Cauchy--Schwarz inequality bounds the average of $|w|$ by
\[|B_t(x)|^{-1/2}\|w\|_{L^2(B_t(x))}\le t^{-d/2}\|u\|_{L^{2}(B_t(x))}\le  Ct^{-d/2}\|u\|_{\Hsc},\]
with $C$ uniform over the fixed finite cover. For $u\ne0$, take $t=\min\{t_0,(\|u\|_{\Hsc}/\|u\|_{C^1})^{2/(d+2)}\}$. Since $\|u\|_{\Hsc}\le C\|u\|_{C^1}$, this gives
\[ \|u\|_{C^0}\le C\|u\|_{\Hsc}^{\,2/(d+2)}\|u\|_{C^1}^{\,d/(d+2)}. \]
Substituting this bound into \cref{lem63FM} and using $\|u\|_{C^1}\le C\|u\|_{C^m}$ yields the stated exponent.
\end{proof}

Now put $u_j=g_{j+1}-g_j$.
Combining \cref{SM1,SM2,SM3} shows that $\sum_{j\ge 0} \|u_j\|_{C^s}<\infty$ and hence $g_j=g_0+\sum_{i=0}^{j-1}u_i$ converges in $C^s(M,E)$.
Each such limit is also the uniform limit of the same sequence
$\{g_j\}$, so it is independent of $m$ and $s$. We denote the limit by $g$.

Note that uniform convergence implies convergence in $\Hsc$, since $M$ is compact and $d\vol_h(M)<\infty$. By \cref{SM1}, the limit in $\Hsc$ is $\Pi g_0$ and therefore for every $F\in \alpha(\Gamma)$, $F^*g=g$ in $\Hsc$. Since $d\vol_h$ is fully supported and $F^*g-g$ is continuous, $F^*g=g$ everywhere on $M$. Hence, $g$ is $\Gamma$-invariant.

Finally, it is enough to show that $g$ is non-degenerate.
The argument here is similar to the end-game of the proof of \cite[Thm 2.4]{BrownFisherHurtado2022}.
Compactness of $M$ gives constants $0<c_0\le C_0<\infty$ such that $c_0h\le g_0\le C_0h$. Every $F\in\alpha(\Gamma)$ preserves $h$, so $c_0h\le F^*g_0\le C_0h$ as well.
This passes to every convex combination $g_j$ and therefore to its limit $g$. Thus $g$ is positive definite at every point and $\Gamma$-invariant. 
For finite $r$, take $m=r-1$ and $s=r-1-\delta$ for each $0<\delta<1$. For $r=\infty$, we may take $m$ arbitrarily large, so the same metric $g$ is smooth. This completes the proof.\end{proof}

It is worthwhile to juxtapose this argument with the end-game in \cite{BrownFisherHurtado2022}, which uses Strong Property (T) to find a smooth invariant metric.
In the last step of the argument in \cite{BrownFisherHurtado2022}, one only has uniform subexponential growth of derivatives. Uniform subexponential growth of the derivative is enough to conclude the subexponential growth in the Sobolev spaces of tensor fields. However, since Brown--Fisher--Hurtado need to work with Sobolev spaces of tensor fields directly, which are not Hilbert spaces, they use Strong Property (T) to average in certain Banach space representations. 

In our case, we work on the Hilbert space directly and run the averaging arguments as in \cite{FisherMargulis2005}.
This is possible precisely because of the existence of a continuous metric.


\subsection{Proof of the main theorems}\label{sec:consequences}

We now turn to the proofs of Theorems \ref{thm:maintool}--\ref{thm:mainpadic}.
We will first prove \cref{thm:maintool}, which we restate for the reader's convenience, and then deduce Theorems \ref{thm:mainsurface}--\ref{thm:mainpadic} as corollaries.


\maintool*


\begin{proof}
The existence of a measurable $\Gamma$-invariant metric is equivalent to a measurable compact reduction of the tangent bundle $TM$ equipped with the derivative cocycle $D\alpha$.
\cref{cor:deriv} then shows that there is a continuous $\Gamma$-invariant Riemannian metric on all of $M$.
By smoothing the metric via \cref{smoothingprop}, we obtain a Riemannian metric in the claimed regularity.
This completes the proof of \cref{thm:maintool}.
\end{proof}


The final two ingredients to conclude Theorems \ref{thm:mainsurface}--\ref{thm:mainpadic} are the well-known reduction theorem of Zimmer for surfaces and cocycle superrigidity for lattices. 
The first statement below is due to Zimmer \cite[Thm 10, Cor 20]{Zimmer1984Kazhdan} and the second is a combination of work of Zimmer \cite[Thm 2.8]{Zimmer1984Volume}, \cite[Thms 6 and 9]{Zimmer1985FiniteType}, Fisher--Margulis \cite{FisherMargulis}, Fisher--Hitchman \cite{FisherHitchman}, and Fisher--Morris--Whyte \cite{FisherMorrisWhyte} applied to the derivative cocycle.


\begin{theorem}[Zimmer's measurable reduction]\label{thm:zimmerreduction}
Let $\Gamma$ be a locally compact, second countable Hausdorff group with Property (T), let $\Sigma$ be a closed surface, and let $\alpha:\Gamma\to \Diff^{1}_{\mu}(\Sigma)$ be a smooth, Borel measure-preserving action on $\Sigma$.
Then the derivative cocycle $D\alpha$ admits a measurable compact reduction.
\end{theorem}


\begin{theorem}[Derivative cocycle superrigidity]\label{thm:cocyclesuperrigid}
Let $\Gamma$ be a lattice in $G=\mathbf G(k)$, where $\mathbf G$ is a connected semisimple algebraic group over a local field $k$ of characteristic zero.
Assume that $G$ has Property (T) and no compact factors.
Let $\mu$ be a Borel probability measure on a closed connected $d$-manifold $M$.
If $d<n_G$, where for non-archimedean $k$ we let $n_G=\infty$, then the derivative cocycle $D\alpha$ of every action $\alpha:\Gamma\to\Diff^1_\mu(M)$ admits a $\mu$-measurable compact reduction.
\end{theorem}



In each of the settings in the introduction, this gives a proof of the corresponding theorem.


\begin{proof}[Proof of \cref{thm:mainsurface}]
Let $\Gamma$ be a discrete group with Property (T) acting by smooth, volume-preserving diffeomorphisms on a surface $\Sigma$.
By Zimmer's measurable reduction theorem, the derivative cocycle admits a $\mu$-measurable compact reduction and therefore \cref{thm:maintool} shows that it preserves a smooth Riemannian metric $g$ on $\Sigma$.
Consequently, the image of $\alpha$ lies in $\mathrm{Isom}(\Sigma,g)$ and is therefore finite.
\end{proof}


\begin{proof}[Proof of Theorems \ref{thm:mainhigherdim}--\ref{thm:mainpadic}]
Let $G=\mathbf G(k)$, where $\mathbf G$ is a connected semisimple algebraic group over a local field $k$ of characteristic zero, and assume that $G$ has Property (T) and no compact factors.
Let $\Gamma$ be a lattice in $G$ acting by smooth, Borel measure-preserving diffeomorphisms on a closed connected $d$-dimensional manifold $M$.
Then when $d<n_G$, derivative cocycle superrigidity gives that $D\alpha$ admits a $\mu$-measurable compact reduction, where $\mu$ is the associated Borel measure.
Consequently, when $d<n_G$ \cref{thm:maintool} shows that this action preserves a smooth Riemannian metric $g$ on $M$.
In particular, the image of $\alpha$ lies in $\mathrm{Isom}(M,g)$, which is a compact group.
When $d<d_G$ as well, this forces the image of $\alpha$ to be finite, as required.
\end{proof}


\bibliographystyle{abbrv}

\bibliography{surface-actions.bib}

\end{document}